\documentclass[pdflatex,sn-mathphys-num]{sn-jnl}

\usepackage{graphicx}%
\usepackage{multirow}%
\usepackage{marvosym}   
\usepackage{amsmath,amssymb,amsfonts}%
\usepackage{amsthm}%
\usepackage{mathrsfs}%
\usepackage[title]{appendix}%
\usepackage{xcolor}%
\usepackage{textcomp}%
\usepackage{manyfoot}%
\usepackage{booktabs}%
\usepackage{algorithm}%
\usepackage{algorithmicx}%
\usepackage[section]{placeins}
\usepackage{algpseudocode}%
\usepackage{listings}%
\usepackage{bm}%
\usepackage{subfigure}%
\usepackage{stmaryrd}
\usepackage{hyperref}

\theoremstyle{thmstyleone}%
\newtheorem{theorem}{Theorem}
\theoremstyle{thmstyletwo}%
\newtheorem{lemma}{Lemma}

\theoremstyle{thmstylethree}%

\begin{document}

\title[Helmholtz transmission problem with generalized impedance boundary condition: Mathematical and numerical analyses]{Helmholtz transmission problem with generalized impedance boundary condition: Mathematical and numerical analyses}


\author[1,2]{\fnm{Zhe} \sur{Zhu}}\email{zhuzheedu@163.com}
\equalcont{These authors contributed equally to this work.}

\author*[3]{\fnm{Lei} \sur{Lin}}\email{linlei@amss.ac.cn}
\equalcont{These authors contributed equally to this work.}

\author[1]{\fnm{Wei} \sur{Yang}}\email{yangweixtu@126.com}

\author[4]{\fnm{Hongtao} \sur{Yang}}\email{hongtao@jlu.edu.cn}

\affil[1]{\orgdiv{School of Mathematics and Computational Science}, \orgname{Xiangtan University}, 
	\orgaddress{\street{North Second Ring Road}, \city{ Xiangtan}, \postcode{411105}, 
		\state{Hunan Province}, \country{China}}}

\affil[2]{\orgdiv{School of Engineering and Management}, \orgname{ Pingxiang University}, \orgaddress{\street{Ping'an North Avenue}, \city{Pingxiang}, \postcode{337000}, \state{Jiangxi Province}, \country{China}}}

\affil[3]{\orgdiv{Academy of Mathematics and Systems Science}, \orgname{Chinese Academy of Sciences}, \orgaddress{\street{Zhongguancun East Road}, \city{Beijing}, \postcode{100080}, \state{Beijing}, \country{China}}}

\affil[4]{\orgdiv{School of Mathematics}, \orgname{Jilin University}, \orgaddress{\street{Qianjin Street}, \city{Changchun}, \postcode{130012}, \state{Jilin}, \country{China}}}


\abstract{This paper considers the scattering by a penetrable, isotropic obstacle with the generalized impedance boundary condition, which asymptotically models the delamination of the boundary of the scatterer. By introducing a Dirichlet-to-Neumann (DtN) operator, the well-posedness of variational problem and its truncated formulation are established in a nonstandard Sobolev space framework. Both a priori and a posteriori error estimates are derived for the DtN finite element method, accounting for the finite element discretization error, the DtN truncation error, and the approximation error arising from the nonhomogeneous transmission data.Numerical experiments are presented to validate theoretical results.}




\maketitle

\section{Introduction}
This paper is interested in the scattering problem for an isotropic material with a delaminated boundary, which can be viewed as coating the boundary of the scatterer with a thin layer of different material from the scatterer. In particular, the thin layer can be asymptotically modeled as an interface, where a generalized impedance boundary condition  is derived \cite{BCH10,Y19,K18}. The generalized impedance boundary conditions are well known for modeling imperfectly conducting and impenetrable obstacles as well as thin coatings \cite{BL96,HJN05,BH10}. Previously, \cite{CHTP16} models the delamination of a thin region on a portion of the boundary of a region within the scatterer. In this paper, the delamination occurs on the entire boundary of the scatterer, which can be modeled by the Helmholtz transmission problem with the generalized impedance boundary condition. Recently, such a generalized impedance boundary condition has also been used in a shape identification problem coming from electrostatics \cite{GHL23}.

Since the Helmholtz transmission problem is usually formulated in the open domain, it is necessary to truncate the unbounded domain into
a bounded computational domain and impose an appropriate boundary condition on the artificial boundary for the application of
the numerical methods, such as the finite difference method and the finite element method (FEM). The absorbing boundary conditions \cite{EM77} and the perfectly matched layers\cite{B94,CW03} are two popular approaches.
Nevertheless, the absorbing boundary conditions are often lack of sufficient accuracy, while the performance of perfectly matched layers is heavily dependent on the choice of medium parameters. As an alternative, the DtN operator \cite{LL25,LLL24} provides an exact transparent boundary condition, which can eliminate spurious reflections and retain physical accuracy. However, the DtN operator is usually in the form of an infinite Fourier series, which must be truncated in practical computation. Such a truncation inevitably introduces additional errors that must be carefully characterized. For  truncation error analysis of the DtN operator, we recommend readers to \cite{XY21,HNPX11}.

The a posteriori error estimates are computable quantities measuring the errors
between discrete problems and original problems, which are also essential to design
the adaptive finite element algorithms. Based on the a posteriori error estimates, the
adaptive finite element methods have the ability of error control and asymptotically
optimal approximation property \cite{BW78}. Recently, efficient adaptive DtN-FEMs \cite{WBLLW15,JLLZ17,LY20,JLLWWZ22} have been developed for solving wave scattering problems, incorporating a posteriori error estimates that account for both finite element approximation errors and truncation errors arising from the truncation of the DtN operator. These truncation errors decay exponentially with respect to the truncation number in the series, and the choice of this parameter is not highly sensitive to the tolerance level specified for adaptive mesh refinement in the finite element algorithm.
Nevertheless, these existing works have been largely limited to traditional boundary conditions such as Dirichlet, Neumann and classical transmission conditions\cite{LL25,LLL24,LY22,JLLZ17,LLL25,WLXY25}. However, for scattering problems with the generalized impedance boundary condition, the rigorous a posteriori analysis of the DtN-FEM remains underdeveloped.

This paper considers the mathematical and numerical analysis of the Helmholtz transmission problem with the generalized impedance boundary condition. The main contributions of this paper are threefold. First, the well-posedness of both the variational problem and its truncated formulation are established in nonstandard Sobolev space framework. Second, the a priori error and a posteriori estimates of the DtN-FEM is derived, accounting for the finite element discretization error, the DtN truncation error, and the approximation error arising from the nonhomogeneous transmission data. Third, based on the a posteriori  error estimate, an effective adaptive finite element algorithm for the Helmholtz transmission with the generalized impedance boundary condition is developed. It is worth emphasizing that the present analysis is not a straightforward extension of that for the classical Helmholtz transmission problem. The generalized impedance condition involves a Laplace-Beltrami operator with complex coefficients and therefore requires a nonstandard Sobolev space in which the interior field has equal-order regularity in the domain and on the transmission boundary. Moreover, the nonhomogeneous transmission condition is imposed at the discrete level through the  orthogonal projection. Consequently, the error does not directly satisfy the homogeneous transmission condition. To overcome this difficulty, a stable lifting is introduced in the a posteriori error analysis, allowing the contribution of approximation error arising from the nonhomogeneous transmission condition. In addition, boundary estimates for the Scott-Zhang quasi-interpolation operator are further employed to control the residual terms associated with the Laplace-Beltrami operator.

The rest of this paper is organized as follows. Section \ref{model} introduces the mathematical formulation of the Helmholtz transmission with the generalized impedance boundary condition. Section \ref{wellposedness} establishes the well-posedness of both variational problem and its truncated formulation.  Section \ref{FEM} develops the finite element discretization of the truncated problem and derives rigorous a priori and a posteriori error estimates. Section \ref{numerical} presents the adaptive FEM algorithm and numerical examples to illustrate theoretical results and efficiency of the proposed method. Section \ref{conclusion} concludes the paper with a summary of the main results and possible directions for future research.

\section{Problem Statement}\label{model}
\subsection{Model problem}
Let $\Omega_i \subset \mathbb{R}^2$ be the interior bounded penetrable obstacle with the boundary $\Gamma$ which can be decomposed into a finite set of $N_{\Gamma}$ smooth surface patches $\left\{\Gamma_j\right\}_{j=1}^{N_{\Gamma}}$, and $\Omega_e=\mathbb{R}^2 \backslash \overline{\Omega_i}$ be the unbounded connected exterior domain.
Denote by $\boldsymbol{\nu}=\left(\nu_1, \nu_2\right)^{\top}$ the unit normal vector to $\Gamma$ directed into $\Omega_e$.  
The trace of $v$ is denoted by $v|_{\Gamma}$ or simply by $v$.

Assume that the incident plane wave $u^i$
is scattered by the obstacle, which gives rise to 
the transmitted field $u$ and the scattered field $u^s$ satisfying the Helmholtz equations
\begin{align*}
	\Delta u+\kappa^2 n_{r} u=0 \quad &\text{in}~ \Omega_i,\\
	\Delta u^s+\kappa^2 u^s=0 \quad &\text{in}~ \Omega_e.
\end{align*}
Here $\kappa$ is the wave number, and $n_{r} \in \mathbb{C} $ is the refractive index  satisfying $\Im n_{r} \geq 0$. The corresponding transmission conditions are 
\begin{align}\label{transmission}
	u=u^s+u^i & \quad \text{on}~ \Gamma, \\
	\frac{\partial u}{\partial \bm{\nu}}-\mu \Delta_{\Gamma} u + \gamma u=\frac{\partial u^s}{\partial \bm{\nu}}+\frac{\partial u^i}{\partial \bm{\nu}} & \quad \text{on} ~ \Gamma,\nonumber
\end{align}
where $\gamma$ and $\mu \in \mathbb{C}$ are impedance parameters,  and $\Delta_{\Gamma}$ is the Laplace-Beltrami operator defined by
\begin{equation*}
	\Delta_{\Gamma} u=\nabla_{\Gamma} \cdot \nabla_{\Gamma} u
\end{equation*}
with the surface gradient 
\begin{equation*}
	\nabla_{\Gamma} u=\nabla u-(\nabla u \cdot \bm{\nu})  \bm{\nu}.
\end{equation*}
For a smooth closed or periodic curve $\widetilde{\Gamma}$, the global surface
integration-by-parts identity
\begin{align}\label{integration by parts}
	\int_{\widetilde{\Gamma}}\Delta_{\widetilde{\Gamma}}u\overline{v}\,\textup{d}s
	=-\int_{\widetilde{\Gamma}}
	\nabla_{\widetilde{\Gamma}}u\cdot\nabla_{\widetilde{\Gamma}}\overline{v}\,\textup{d}s
\end{align}
holds directly. However, 
$\Gamma=\bigcup_{j=1}^{N_{\Gamma}}\Gamma_j$ is only piecewise smooth,
so the Laplace--Beltrami operator and the corresponding
integration-by-parts formula are understood patchwise. For sufficiently
smooth $u$ and $v$, it holds that
\begin{equation*}
	\int_{\Gamma_j} \Delta_{\Gamma}u\overline{v}\,\textup{d}s
	=-\int_{\Gamma_j}
	\nabla_{\Gamma}u\cdot\nabla_{\Gamma}\overline{v}\,\textup{d}s
	+\sum_{\bm{x}\in\partial\Gamma_j}
	\nabla_{\Gamma}u(\bm{x})\cdot\bm{n}_{\partial\Gamma_j}
	\overline{v}(\bm{x}),
\end{equation*}
where $\bm{n}_{\partial\Gamma_j}$ denotes the outward unit co-normal at
the endpoints of $\Gamma_j$; see also \cite{KCDQ15}. Thus, in order to
recover the global identity (\ref{integration by parts}) after summing
over all boundary patches, the endpoint contributions from adjacent
patches must cancel, which motivates the interface compatibility
condition
\begin{equation*}
	\nabla_{\Gamma}u|_{\Gamma_j}\cdot\bm{n}_{\partial\Gamma_j}
	+\nabla_{\Gamma}u|_{\Gamma_k}\cdot\bm{n}_{\partial\Gamma_k}=0
	\quad\textup{on}~
	\partial\Gamma_j\cap\partial\Gamma_k.
\end{equation*}
For analytical purposes of well-posedness of the direct problem, we assume that $\Re(\gamma)>0$, $\Im(\gamma)\leq0$, $\Re(\mu)>0$ and $\Im(\mu)\leq0$.  
In order to ensure the uniqueness of the solution to the transmission problem, the scattered field $u^s$ is required to satisfy the Sommerfeld radiation condition at infinity
\begin{equation*}
	\lim _{r \rightarrow \infty} r^{1 / 2}\left(	\frac{\partial  u^s}{\partial r}-\mathrm{i} \kappa u^s\right)=0, \quad r=|\bm{x}|.
\end{equation*}

\begin{figure}[htbp]
	\centering
	\includegraphics[width=0.5\textwidth]{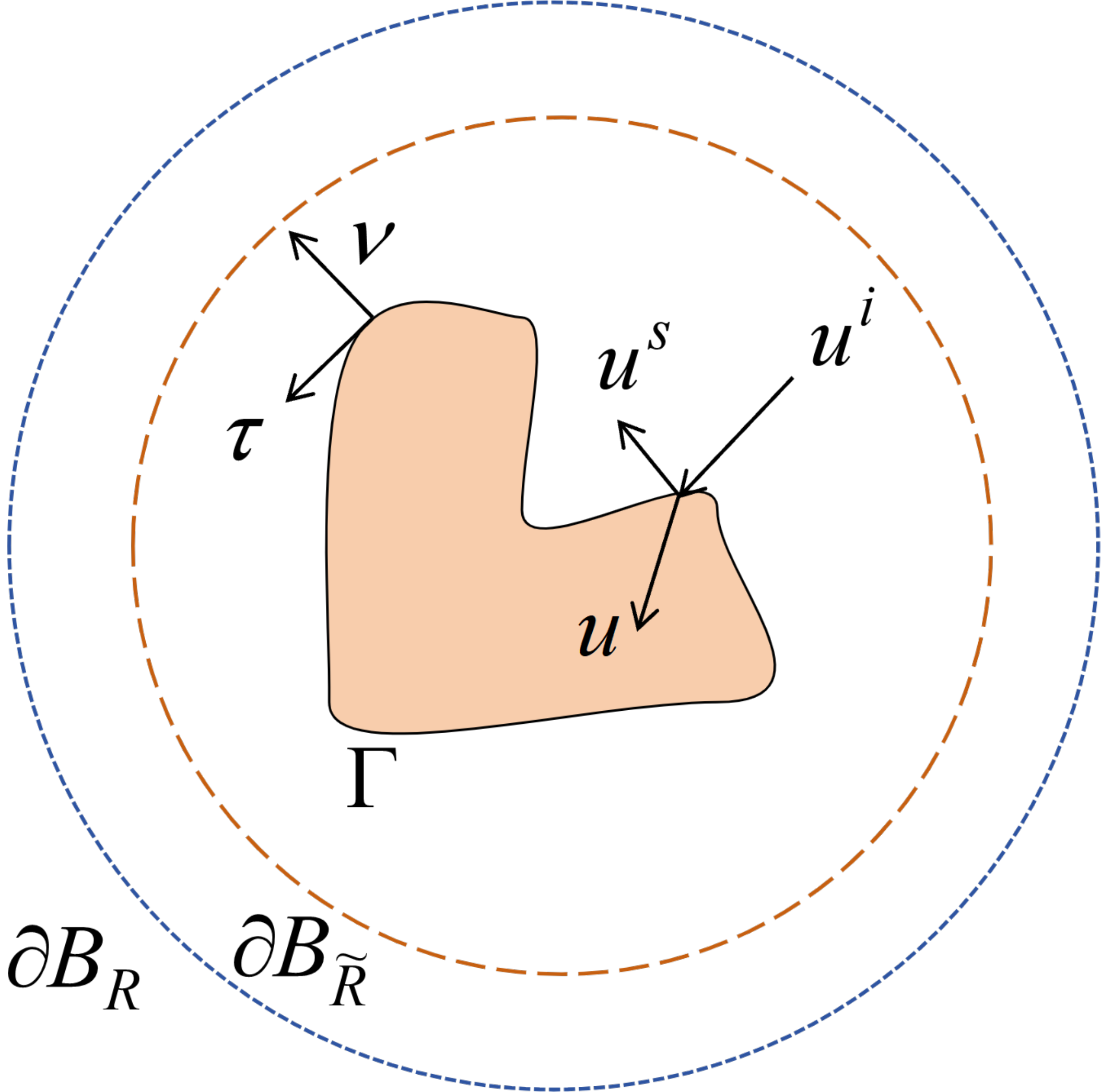}
	\caption{Geometry setting of Helmholtz transmission with generalized impedance boundary condition}
	\label{model picture}
\end{figure}

Summarizing the above discussion, the Helmholtz transmission problem with the generalized impedance boundary condition is formulated as: Given $u^i$, to find the transmitted field $u$ and the scattered field $u^s$ such that
\begin{align} \label{unbound}
	\Delta u+\kappa^2n_{r} u = 0 & \quad \text{in}~ \Omega_i, \nonumber\\
	\Delta u^s+\kappa^2 u^s = 0 & \quad \text{in} ~ \Omega_e, \nonumber\\
	u=u^s+u^i & \quad \text{on}~ \bigcup_{j=1}^{N_{\Gamma}}\Gamma_j, \\
	\frac{\partial u}{\partial \bm{\nu}}-\mu \Delta_{\Gamma} u + \gamma u=\frac{\partial u^s}{\partial \bm{\nu}}+\frac{\partial u^i}{\partial \bm{\nu}} & \quad \text{on} ~ \bigcup_{j=1}^{N_{\Gamma}}\Gamma_j,\nonumber\\
	\nabla_{\Gamma}u|_{\Gamma_j}\cdot\bm{n}_{\partial\Gamma_j}
	+\nabla_{\Gamma}u|_{\Gamma_k}\cdot\bm{n}_{\partial\Gamma_k}=0
	&\quad\text{on}~
	\partial\Gamma_j\cap\partial\Gamma_k,\nonumber\\
	\frac{\partial  u^s}{\partial r}  - \mathrm{i} \kappa u^s = o(r^{-1/2}) &\quad \text{as}~ r = |\bm{x}| \to \infty \nonumber.
\end{align}

The uniqueness result of problem (\ref{unbound}) is presented in the following theorem.
\begin{theorem}\label{uniqueness}
	The problem (\ref{unbound}) admits at most one solution.
\end{theorem}

\begin{proof}
	Let $\Omega=B_R:=\left\{\boldsymbol{x} \in \mathbb{R}^2:|\boldsymbol{x}|<R\right\}$ be the ball with radius $R$ and choose sufficiently large $R>0$ such that $\overline{\Omega_i} \subset B_R$. Denote by $\Omega_R = B_R\backslash \overline{\Omega_i} $. Then assuming $u^i=0$, the integration by parts formulation (\ref{integration by parts}) on $\Gamma$ satisfied by the Laplace-Beltrami operator gives
	
	\begin{equation*}
		\int_{\partial B_R} \frac{\partial u^s}{\partial r} \overline{w} \textup{d} s=\int_{\Omega_i}\left(\nabla u \cdot \nabla \overline{v}-\kappa^2n_{r} u \overline{v}\right) \text{d}\bm{x}+ \int_{\Omega_R}\left(\nabla u^s \cdot \nabla \overline{w}-\kappa^2 u^s \overline{w}\right) \text{d} \bm{x} +\int_{\Gamma}\left(\mu\nabla_{\Gamma} u \cdot \nabla_{\Gamma} \overline{v}+\gamma u \overline{v}\right) \text{d}s.
	\end{equation*}
	Therefore, by taking $v=u$, $w=u^s$ and the imaginary part of this equation we get
	\begin{equation*}
		\Im \left(\int_{\partial B_R} \frac{\partial u^s}{\partial r} \overline{u^s} \textup{d} s\right)=-\Im\left(n_{r}\right)\int_{\Omega_i}\kappa^2\left|u\right|^2\textup{d} \bm{x}+\int_{\Gamma} \left(\Im \left(\mu \right) \left|\nabla_{\Gamma} u \right|^2 +\Im \left(\gamma \right)\left| u \right|^2 \right)\textup{d} s\leq 0
	\end{equation*}
	thanks to the assumptions on the boundary coefficients.
	Thus by applying the Rellich lemma and the unique continuation principle for the Helmholtz equation yields that $u^s=0$ in $\mathbb{R}^2 \backslash \overline{\Omega_i}$, which further implies $u^s=0$ and $\frac{\partial u^s}{\partial \bm{\nu}}=0 $ on $\Gamma$. From the transmission condition(\ref{transmission}) we can now conclude that $u|_\Gamma=0$ and $\frac{\partial u}{\partial \bm{\nu}}|_\Gamma=0$ immediately. Finally, by Holmgren's Theorem, as stated in \cite{H15}, we have $u=0$ in $\Omega_i$. This completes the proof.
\end{proof}

\subsection{DtN operator}
Since the problem (\ref{unbound}) is imposed in an unbounded domain, an artificial boundary condition is needed for practical computation. In this paper, we introduce the transparent boundary condition for domain truncation.
Let $\Omega = B_R=\left\{\boldsymbol{x} \in \mathbb{R}^2:|\boldsymbol{x}|<R\right\}$ and $B_{\tilde{R}}=\left\{\boldsymbol{x} \in \mathbb{R}^2:|\boldsymbol{x}|<\tilde{R}\right\}$ be balls with radius $R$ and $\tilde{R}$, respectively, where $R>\tilde{R}>0$. Denote by $\Omega_R = B_R\backslash \overline{\Omega_i} $. Assume that $\tilde{R}$ is large enough such that $\overline{\Omega_i} \subset B_{\tilde{R}} \subset B_R$.  For notation brevity, we set $q=\tilde{R}/R$ satisfying $0<q<1$. Throughout the paper, $(\cdot, \cdot)_X$ denotes the inner product on a complex Hilbert space $X$,  and $\langle\cdot,\cdot\rangle_{X^{\prime}, X}$ denotes the duality pairing between the anti-dual space $X^{\prime}$ and $X$.

For any $w \in L^2(\partial B_R)$, it admits the following Fourier series expansion
\begin{equation*}
	w(R,\theta) = \displaystyle \sum_{n \in \mathbb{Z}} \hat{w}_n(R) e^{\mathrm{i}n\theta}, \quad  \hat{w}_n(R)=\frac{1}{2\pi}\int_{0}^{2\pi} w(R,\theta) e^{-\mathrm{i}n\theta} \text{d} \theta.
\end{equation*}
For any $s>0$, define the trace space on $\partial B_R$
as
\begin{equation*}
	H^s(\partial B_R) = \{ w \in L^2(\partial B_R): \|w\|_{H^s(\partial B_R)} < \infty\},
\end{equation*}
which is equipped with the following norm
\begin{equation*}
	\| w \|_{H^s(\partial B_R)} = \left( 2\pi \sum_{n \in \mathbb{Z}} (1+n^2)^s|\hat{w}_n(R)|^2\right)^{1/2}.
\end{equation*}
The inner product on $L^2(\partial B_R)$ is defined by
\[
(v,w)_{L^2(\partial B_R)}
:=\int_{\partial B_R}v\overline{w}\,\mathrm{d}s.
\]
The dual space of $H^s(\partial B_R)$ is $H^{-s}(\partial B_R)$, where the corresponding duality pairing is denoted by
\[
\langle v,w\rangle_{\partial B_R}
:=
\langle v,w\rangle_{H^{-s}(\partial B_R),H^s(\partial B_R)}.
\]

In the exterior domain $\mathbb{R}^2 \backslash \overline{B}_R$, the solution of the Helmholtz equation in the polar coordinates can be rewritten in the following infinite series form
\begin{equation}\label{p_express}
	w(r,\theta) = \sum_{n \in \mathbb{Z}} \frac{H^{(1)}_{n}(\kappa r)}{H^{(1)}_{n}(\kappa R)} \hat{w}_n(R) e^{\mathrm{i}n\theta}, \quad r \ge R,
\end{equation}
where $H^{(1)}_{n}(\cdot)$ is the Hankel function of the first kind with order $n$.
Given $w \in H^{1/2}(\partial B_R)$, we introduce the DtN operator $\mathscr{T}: H^{1/2}(\partial B_R) \to H^{-1/2}(\partial B_R)$, which is defined by
\begin{equation}\label{DtN}
	\mathscr{T} w(R,\theta) =  \sum_{n \in \mathbb{Z}}\frac{\kappa H^{(1)\prime}_{n}(\kappa R)}{H^{(1)}_{n}(\kappa R)} \hat{w}_n(R) e^{\mathrm{i}n\theta}
\end{equation}
It follows from (\ref{p_express}) and (\ref{DtN}) that the transparent boundary condition is defined by
\begin{equation*}
	\frac{\partial  w}{\partial r} = \mathscr{T} w \quad \text{on}~ \partial B_R.
\end{equation*}

With the help of the above transparent boundary condition, the problem (\ref{unbound}) can be equivalently reformulated as: Given $u^i$, find $u$ and $u^s$ such that
\begin{align}\label{DtN problem}
	\Delta u+\kappa^2n_{r} u = 0 & \quad \text{in}~ \Omega_i, \nonumber\\
	\Delta u^s+\kappa^2 u^s = 0 & \quad \text{in} ~ \Omega_R, \nonumber\\
	u=u^s+u^i & \quad \text{on}~ \bigcup_{j=1}^{N_{\Gamma}}\Gamma_j, \\
	\frac{\partial u}{\partial \bm{\nu}}-\mu \Delta_{\Gamma} u + \gamma u=\frac{\partial u^s}{\partial \bm{\nu}}+\frac{\partial u^i}{\partial \bm{\nu}} & \quad \text{on} ~ \bigcup_{j=1}^{N_{\Gamma}}\Gamma_j,\nonumber\\
	\nabla_{\Gamma}u|_{\Gamma_j}\cdot\bm{n}_{\partial\Gamma_j}
	+\nabla_{\Gamma}u|_{\Gamma_k}\cdot\bm{n}_{\partial\Gamma_k}=0
	&\quad\text{on}~
	\partial\Gamma_j\cap\partial\Gamma_j,\\
	\frac{\partial  u^s}{\partial r} = \mathscr{T} u^s &\quad \text{on}~ \partial B_R \nonumber.
\end{align}

At the end of this subsection, we give several classical estimates of DtN operators and the trace theorem, which can also be found in \cite{JLLZ17,HNPX11,BH10}. 
For brevity, the notations $a \lesssim b$ and $a \gtrsim b $ are introduced to imply that $a \leq Cb$ and $a \geq Cb$, respectively.
\begin{lemma}\label{bounded estimate}
	The DtN operator $\mathscr{T}: H^{1 / 2}\left(\partial B_R\right) \rightarrow H^{-1 / 2}\left(\partial B_R\right)$ is bounded, i.e., 
	\begin{equation*}
		\left\|\mathscr{T} w\right\|_{H^{-1 / 2}\left(\partial B_R\right)} \lesssim \|w\|_{H^{1 / 2}\left(\partial B_R\right)}, \quad \forall w \in H^{1 / 2}\left(\partial B_R\right).
	\end{equation*}
\end{lemma}

\begin{lemma}\label{real and imag}
	For any $w \in H^{1 / 2}\left({\partial B_R}\right)$,  one has
	\begin{equation*}
		\Re\left\langle \mathscr{T} w, w\right\rangle_{_{\partial B_R}} \leq 0, \quad \Im\left\langle \mathscr{T} w, w\right\rangle_{_{\partial B_R}} \geq 0.
	\end{equation*}
\end{lemma}

\begin{lemma}\label{trace}
	For any $w \in H^1(\Omega)$, there holds
	\begin{equation*}
		\| w\|_{H^{1/2}(\partial B_R)} \lesssim \| w\|_{H^1(\Omega)},\quad
		\| w\|_{H^{1/2}(\partial B_{\tilde{R}})} \lesssim \| w\|_{H^1(\Omega)}.
	\end{equation*}
\end{lemma}

\section{Well-posedness analysis}\label{wellposedness}
\subsection{Variational problem}

In well-posedness analysis of the problem (\ref{DtN problem}), we are facing the difficulty of dealing with the generalized impedance boundary condition, which involves higher-order derivatives on $\Gamma$ resulting from the Laplace-Beltrami operator. Consequently, the $H^{1 / 2}(\Gamma)$-regularity ensured by the standard trace theorem for the $H^1$ Sobolev space  is insufficient to define a suitable weak formulation associated with the problem (\ref{DtN problem}). 
Since $\Gamma=\bigcup_{j=1}^{N_\Gamma}\Gamma_j$ is piecewise smooth,
we define the nonstandard Sobolev spaces
\[
H^m(\Omega_i;\Gamma)
:=
\left\{
u\in H^m(\Omega_i):
u|_{\Gamma_j}\in H^m(\Gamma_j),
\quad j=1,\ldots,N_\Gamma
\right\},
\qquad m\ge 1,
\]
equipped with the graph norm
\[
\|u\|_{H^m(\Omega_i;\Gamma)}
:=
\left(
\|u\|_{H^m(\Omega_i)}^2
+
\sum_{j=1}^{N_\Gamma}
\|u\|_{H^m(\Gamma_j)}^2
\right)^{1/2}.
\]
In particular, for $m=1$, the global $H^{1 / 2}(\Gamma)$-regularity of the trace and the piecewise $H^1\left(\Gamma_j\right)$-regularity imply that $u \in H^1(\Gamma)$  and $\|u\|_{H^1(\Gamma)}^2=\sum_{i=1}^{N_{\Gamma}}\|u\|_{H^1\left(\Gamma_j\right)}^2 $.

For convenience of the subsequent analysis, define the product Sobolev spaces
\begin{align*}
	&\mathcal{H}^m(\Omega;\Gamma):=H^m(\Omega_i;\Gamma)\times H^m(\Omega_R),\quad m\geq 1,\\
	&\mathcal{H}_{\Gamma}^m(\Omega;\Gamma):=\left\{(v, w) \in \mathcal{H}^m(\Omega;\Gamma): v=w ~ \text{on} ~\Gamma\right\},\quad m\geq 1,
\end{align*}
equipped with the norm
\begin{equation*}
	\|\bm{V}\|_{\mathcal{H}^m(\Omega;\Gamma)}=\left(\|v\|_{H^m(\Omega_i;\Gamma)}^2+\|w\|_{H^m(\Omega_R)}^2\right)^{1 / 2}, \quad \forall \bm{V}=(v, w) \in \mathcal{H}^m(\Omega;\Gamma).
\end{equation*}

Similarly, we define
\begin{align*}
	L^2(\Omega;\Gamma):=L^2(\Omega_i)\times L^2(\Gamma) \times L^2(\Omega_R),
\end{align*}
equipped with the norm
\begin{align*}
	\|\bm{V}\|_{L^2(\Omega;\Gamma)}^2
	:=
	\|v\|_{L^2(\Omega_i)}^2+\|v\|_{L^2(\Gamma)}^2+\|w\|_{L^2(\Omega_R)}^2.
\end{align*}

With the help of the Green's first theorem and the formulation (\ref{integration by parts}), the variational formulation of the transmission problem (\ref{DtN problem}) is formulated as: Given $u^i \in H^{1/2}
(\Gamma)$, find  $\bm{U}=(u,u^s) \in \mathcal{H}^1(\Omega;\Gamma)$ such that $u - u^s = u^i$ on $\Gamma$ and
\begin{equation}\label{variational problem}
	A(\bm{U}, \bm{V})=\ell(\bm{V}),\quad ~\forall \bm{V}\in \mathcal{H}_{\Gamma}^1(\Omega;\Gamma),
\end{equation} 
where 
\begin{align}\label{auv}
	A(\bm{U}, \bm{V}) = &a_1(u, v)+a_2\left(u^s, w\right)+a_3\left(u, v\right)+b\left(u^s, w\right)
\end{align}
with
\begin{align*}
	a_1(u, v) & =\int_{\Omega_i}\left(\nabla u \cdot \nabla \overline{v}-\kappa^2n_{r} u \overline{v}\right) \text{d}\bm{x}, \\
	a_2\left(u^s, w\right) & =\int_{\Omega_R}\left(\nabla u^s \cdot \nabla \overline{w}-\kappa^2 u^s \overline{w}\right) \text{d} \bm{x}, \\
	a_3(u, v) & =\int_{\Gamma}\left(\mu\nabla_{\Gamma} u \cdot \nabla_{\Gamma} \overline{v}+\gamma u \overline{v}\right) \text{d}s, \\
	b\left(u^s, w\right) & =-\int_{\partial B_R}\mathscr{T} u^s \overline{w} \text{d} s,
\end{align*}
and $\ell$ defined by
\begin{equation}\label{righthand}
	\ell(\bm{V})  =\int_{\Gamma} \frac{\partial u^i}{\partial \bm{\nu}} \overline{w} \text{d} s,
\end{equation}
is a linear functional dependent on $\partial u^i/\partial \bm{\nu} \in H^{-1/2}(\Gamma)$.

The G\r{a}rding's inequality of the sesquilinear form $A(\cdot, \cdot)$ in the variational formulation (\ref{variational problem}) can be established directly via the  Cauchy-Schwarz inequality and Lemmas \ref{bounded estimate}-\ref{trace}.
\begin{lemma}\label{a garding}
	The sesquilinear form $A(\cdot, \cdot)$ in (\ref{auv}) is bounded 
	\begin{equation*}
		\left|A(\bm{U}, \bm{V})\right|\lesssim
		\| \bm{U} \|_{\mathcal{H}^1(\Omega;\Gamma)} \| \bm{V} \|_{\mathcal{H}^1(\Omega;\Gamma)}, \quad\forall \bm{U}, \bm{V} \in \mathcal{H}_{\Gamma}^1(\Omega;\Gamma),
	\end{equation*}
	and satisfies the G\r{a}rding's inequality
	\begin{equation*}
		\Re\{ A(\bm{V},\bm{V})+(\mathcal{C}\bm{V},\bm{V})_{\mathcal{H}_{\Gamma}^1(\Omega;\Gamma)} \}\gtrsim \|\bm{V}\|_{\mathcal{H}_{\Gamma}^1(\Omega;\Gamma)}^2, \quad \forall \bm{V} \in \mathcal{H}_{\Gamma}^1(\Omega;\Gamma),
	\end{equation*}
	where $\mathcal{C}:\mathcal{H}_{\Gamma}^1(\Omega;\Gamma)\rightarrow \mathcal{H}_{\Gamma}^1(\Omega;\Gamma)$ is a compact operator and $(\cdot,\cdot)_{\mathcal{H}_{\Gamma}^1(\Omega;\Gamma)}$ is the inner product on $\mathcal{H}_{\Gamma}^1(\Omega;\Gamma)$.
\end{lemma}
\begin{proof}
	Firstly, it obviously follows from the Cauchy-Schwartz inequality, Lemma \ref{bounded estimate} and Lemma \ref{trace} that 
	\begin{equation*}
		\left|A(\bm{U}, \bm{V})\right|\lesssim
		\| \bm{U} \|_{\mathcal{H}^1(\Omega;\Gamma)} \| \bm{V} \|_{\mathcal{H}^1(\Omega;\Gamma)}.
	\end{equation*}
	Introducing a limiting operator $\mathscr{T}_0:H^{1/2}(\partial B_R)\rightarrow H^{-1/2}(\partial B_R)$ defined as
	\begin{equation*}
		\mathscr{T}_0 w = -\sum_{n \in \mathbb{Z}} \frac{|n|}{R} \hat{w}_n(R) e^{\mathrm{i}n\theta},
	\end{equation*} 
	it follows that 
	\begin{equation*}
		-\int_{\partial B_R} \mathscr{T}_0 w \overline{w} \textup{d} s=\sum_{n \in \mathbb{Z}} \frac{|n|}{R}\left|\hat{w}_n(R)\right|^2\geq 0,
	\end{equation*} 
	and the operator $\mathscr{T}-\mathscr{T}_0: H^{1 / 2}\left(\partial B_R\right)\rightarrow H^{-1 / 2}\left(\partial B_R\right)$ is compact \cite{CC06}.   
	Then the bounded sesquilinear form $A: \mathcal{H}_{\Gamma}^1(\Omega;\Gamma) \times \mathcal{H}_{\Gamma}^1(\Omega;\Gamma) \rightarrow \mathbb{C}$ defined by (\ref{auv}) can be decomposed by
	\begin{equation*}
		A(\bm{V}, \bm{V})=A_1(\bm{V}, \bm{V})+A_2(\bm{V}, \bm{V}),
	\end{equation*}
	where
	\begin{align*}
		A_1(\bm{V}, \bm{V}) =&\int_{\Omega_i}|\nabla v|^2 \text{d} \bm{x}+ \int_{\Omega_i} |v|^2 \text{d} \bm{x}+\int_{\Omega_R}|\nabla w|^2 \text{d} \bm{x}+ \int_{\Omega_R} |w|^2 \text{d} \bm{x}
		\\ 
		&+\mu \int_{\Gamma}  \left|  \nabla_{\Gamma} v \right|^2 \textup{d} s
		+\int_{\Gamma} |v|^2  \textup{d} s- \int_{\partial B_R} \mathscr{T}_0 w\overline{w}\textup{d} s
	\end{align*}
	and
	\begin{align*}
		A_2(\bm{V}, \bm{V})=&-(\kappa^2n_{r}+1)\int_{\Omega_i} |v|^2 \text{d}\bm{x}-(\kappa^2 +1)\int_{\Omega_R} |w|^2 \text{d}\bm{x}\\
		&+\left(\gamma-1\right) \int_{\Gamma} |v|^2  \textup{d} s- \int_{\partial B_R} \left(\mathscr{T}-\mathscr{T}_0 \right) w\overline{w} \textup{d} s.
	\end{align*}  
	It is straightforward to verify that
	\begin{equation*}
		\Re \{A_1(\bm{V},\bm{V}) \}\gtrsim \|\bm{V}\|_{\mathcal{H}^1(\Omega;\Gamma)}^2, \quad\forall\bm{V}\in\mathcal{H}_{\Gamma}^1(\Omega;\Gamma),
	\end{equation*}
	and $A_2(\cdot, \cdot)$ gives rise to a compact operator
	$\mathcal{C}: \mathcal{H}_{\Gamma}^1(\Omega;\Gamma) \rightarrow \mathcal{H}_{\Gamma}^1(\Omega;\Gamma)$ such that the desired G\r{a}rding's inequality holds  which completes the proof.
\end{proof}
The well-posedness of the variational formulation (\ref{variational problem}) is a straightforward application of the Fredholm alternative theorem, Lemma \ref{a garding} as well as Theorem \ref{uniqueness}. Detailed steps are omitted here for brevity. 
\begin{theorem}\label{unbounded problem}
	The variational problem (\ref{variational problem}) admits a unique weak solution $\bm{U} \in \mathcal{H}_{\Gamma}^1(\Omega;\Gamma)$ and the following inf-sup condition holds
	\begin{align}\label{infsup}
		\sup_{0 \neq \bm{V} \in \mathcal{H}_{\Gamma}^1(\Omega;\Gamma)} \frac{\left|A(\bm{U},\bm{V}) \right|}{\|\bm{V}\|_{\mathcal{H}^1(\Omega;\Gamma)}} \gtrsim  \|\bm{U}\|_{\mathcal{H}^1(\Omega;\Gamma)},
		\quad ~\forall \bm{U} \in \mathcal{H}_{\Gamma}^1(\Omega;\Gamma).
	\end{align}
\end{theorem}  

\subsection{The truncated problem}
It's worth pointing out that the DtN operator $\mathscr{T}$ defined in (\ref{DtN}) is given in the form of infinite series.
To obtain a feasible numerical algorithm, the nonlocal operator $\mathscr{T}$ needs to be truncated. Given a sufficiently large $N$,  the  
truncated DtN operator $\mathscr{T}_N$  is defined as
\begin{equation*}\label{trDtN}
	\left(\mathscr{T}_N w \right)(R,\theta) =  \sum_{|n| \leq N} \frac{\kappa H^{(1)\prime}_{n}(\kappa R)}{H^{(1)}_{n}(\kappa R)} \hat{w}_n(R) e^{\mathrm{i}n\theta}.
\end{equation*}
Using the above truncated DtN operator $\mathscr{T}_N$, one can obtain the truncated problem of the variational formulation (\ref{variational problem}): Given $u^i \in H^{1/2}
(\Gamma)$, find $\bm{U}^N=(u^N,u^{s,N}) \in \mathcal{H}^1(\Omega;\Gamma)$
such that $u^N - u^{s,N} = u^i$ on $\Gamma$ and
\begin{equation}\label{varationalN}
	A^N(\bm{U}^N, \bm{V})=\ell(\bm{V}), \quad ~\forall \bm{V} \in \mathcal{H}_{\Gamma}^1(\Omega;\Gamma),
\end{equation}
where 
\begin{align}
	A^N\left(\bm{U}^N,\bm{V}\right)=&a_1(u^N, v)+a_2\left(u^{s,N}, w\right)+a_3\left(u^N, v\right)+b^N\left(u^{s,N}, w\right),\label{an}
\end{align}
with
\begin{align*}
	a_1(u^N, v) & =\int_{\Omega_i}\left(\nabla u^N \cdot \nabla \overline{v}-\kappa^2n_{r} u^N \overline{v}\right) \text{d}\bm{x}, \\
	a_2\left(u^{s,N}, w\right) & =\int_{\Omega_R}\left(\nabla u^{s,N} \cdot \nabla \overline{w}-\kappa^2 u^{s,N} \overline{w}\right) \text{d} \bm{x}, \\
	a_3(u^N, v) & =\int_{\Gamma}\left(\mu\nabla_{\Gamma} u^N \cdot \nabla_{\Gamma} \overline{v}+\gamma u^N \overline{v}\right) \text{d}s, \\
	b^N\left(u^{s,N}, w\right) & =-\int_{\partial B_R}\mathscr{T}_N u^{s,N} \overline{w} \text{d} s.
\end{align*}

Analogous to the proof of Lemma \ref{a garding}, the following G\r{a}rding's inequality for the  sesquilinear form $A^N(\cdot, \cdot)$ of the truncated variational problem (\ref{varationalN}) can be obtained.

\begin{lemma}
	The sesquilinear form $A^N(\cdot, \cdot)$ in (\ref{an}) is bounded
	\begin{equation*}
		\left|A^N(\bm{U}, \bm{V})\right|\lesssim
		\| \bm{U} \|_{\mathcal{H}^1(\Omega;\Gamma)} \| \bm{V} \|_{\mathcal{H}^1(\Omega;\Gamma)}, \quad\forall \bm{U}, \bm{V} \in \mathcal{H}_{\Gamma}^1(\Omega;\Gamma),
	\end{equation*}
	and satisfies the G\r{a}rding's inequality
	\begin{equation*}
		\Re\{ A^N(\bm{V}, \bm{V})+(\mathcal{C}\bm{V},\bm{V})_{\mathcal{H}_{\Gamma}^1(\Omega;\Gamma)} \}\gtrsim \|\bm{V} \|_{\mathcal{H}_{\Gamma}^1(\Omega;\Gamma)}^2, \quad \forall \bm{V} \in \mathcal{H}_{\Gamma}^1(\Omega;\Gamma).
	\end{equation*}
\end{lemma}
The well-posedness of the truncated variational problem (\ref{varationalN}) is established in the following theorem, where the proof follows by a similar contradiction argument in \cite[Theorem 4.1]{GYX17}. 
\begin{theorem}
	There exists a constant $N_0>0$ such that for any $N \geq N_0$, the truncated variational problem (\ref{varationalN}) admits a unique weak solution $\bm{U}^N \in \mathcal{H}^1(\Omega;\Gamma)$ and the following inf-sup condition holds
	\begin{equation*}
		\sup_{0 \neq \bm{V} \in \mathcal{H}_{\Gamma}^1(\Omega;\Gamma)} \frac{\left|A^N(\bm{U}^N,\bm{V}) \right|}{\|\bm{V}\|_{\mathcal{H}^1(\Omega;\Gamma)}} \gtrsim  \|\bm{U}^N\|_{\mathcal{H}^1(\Omega;\Gamma)},
		\quad ~\forall \bm{U}^N \in \mathcal{H}_{\Gamma}^1(\Omega;\Gamma).
	\end{equation*}
\end{theorem}

\section{Finite element analysis}\label{FEM}
\subsection{Finite element approximation}
In this subsection, the discrete problem of (\ref{varationalN}) is addressed by using the finite element approximation. For simplicity, we ignore the discussion of the approximation error between the boundaries $\Gamma, \partial B_R$ and the finite element mesh, which does not belong to the main scopes of this work. For the error analysis of isoparametric elements for problems with the generalized impedance boundary condition, interested readers can refer to \cite{CGP24}.

Let 
$\mathcal{M}_{h} = \mathcal{M}_{h,i} \bigcup \mathcal{M}_{h,e}$, where $h$ is the mesh size,
$\mathcal{M}_{h,i}$ and $\mathcal{M}_{h,e}$ are the respective regular triangulations of $\Omega_i$ and $\Omega_R$. 
Assume that $X_{h,i} \subset H^1(\Omega_i)$ and $X_{h,e} \subset H^1(\Omega_R)$ are the standard conforming finite element spaces 
\begin{align*}
	X_{h,i}&:=\{ v_h \in C(\overline{\Omega_i}): v_h|_T \in P_1(T) ~\text{for all} ~T \in \mathcal{M}_{h,i} \},\\
	X_{h,e}&:=\{ w_h \in C(\overline{\Omega_R}): w_h|_T \in P_1(T) ~\text{for all} ~T \in \mathcal{M}_{h,e} \},
\end{align*} 
where $P_1(T)$ denotes the set of all polynomials of degree no more than one.  
In addition, the boundary mesh inherited from $\mathcal{M
}_h$ is set as
\begin{equation*}
	\mathcal{S}_h	=\{ S \in \Gamma; ~\textup{there exists some}~ T \in \mathcal{M}_h ~\textup{such that}~ S=T\cap\Gamma  \}.
\end{equation*}

For convenience of the subsequent error analysis, introduce the product finite element spaces 
\begin{align*}
	&\mathcal{H}_h := X_{h,i} \times X_{h,e} \subset \mathcal{H}^1(\Omega;\Gamma),\\
	&\mathcal{H}_{\Gamma,h}=\left\{\left(v_h, w_h\right) \in \mathcal{H}_h: v_h=w_h~ \text{on}~ \Gamma\right\}.
\end{align*} 
Let $X_{\Gamma,h}$ denote the restriction of $X_{h,i}$ (or $X_{h,e}$) to $\Gamma$ which consists of piecewise linear functions on $\Gamma$.
Define the orthogonal projection \cite{GYX17} $Q^h: L^2(\Gamma) \rightarrow  X_{\Gamma,h}$  as follows 
\begin{equation*}
	( Q^h u^i, \chi)_{L^2(\Gamma)}=( u^i, \chi)_{L^2(\Gamma)}, \quad \forall \chi \in X_{\Gamma,h},
\end{equation*}
where $(\cdot, \cdot)_{L^2(\Gamma)}$ denotes the inner product on $L^2(\Gamma)$. It follows that for any $f \in H^r(\Gamma)$,
\begin{align*}
	\left\|f-Q^h f\right\|_{L^2(\Gamma)} & \leq c h^r\|f\|_{H^r(\Gamma)}, \quad 0<r<2, \\
	\left\|f-Q^h f\right\|_{H^{-1 / 2}(\Gamma)} & \leq c h^{r+1 / 2}\|f\|_{H^r(\Gamma)}, \quad 0<r<2,
\end{align*}
which further implies that
\begin{equation}\label{projection}
	\left\|f-Q^h f\right\|_{H^{-s}(\Gamma)} \leq c h^{r+s}\|f\|_{H^r(\Gamma)}, \quad 0<r<2,~0 \leq s \leq 1 / 2
\end{equation}
by interpolation.

Then the finite element approximation to the truncated variational problem (\ref{varationalN}) reads as: Given $u^i \in H^{1/2}(\Gamma)$, to find $\bm{U}_h^N=(u_h^N,u_h^{s,N}) \in \mathcal{H}_h$
such that $u_h^N - u_h^{s,N} = Q^h u^i$ on $\Gamma$ and
\begin{equation}\label{varationalFEM}
	A^N(\bm{U}_h^N, \bm{V}_h)=\ell(\bm{V}_h), \quad ~\forall \bm{V}_h=(v_h,w_h) \in \mathcal{H}_{\Gamma,h},
\end{equation} 
where
\begin{align*}
	A^N\left(\bm{U}_h^N,\bm{V}_h\right)=&a_1(u_h^N, v_h)+a_2\left(u_h^{s,N}, w_h\right)+a_3\left(u_h^N, v_h\right)+b^N\left(u_h^{s,N}, w_h\right)
\end{align*}
with
\begin{align*}
	a_1(u_h^N, v_h) & =\int_{\Omega_i}\left(\nabla u_h^N \cdot \nabla \overline{v}_h-\kappa^2n_{r} u_h^N \overline{v}_h\right) \text{d}\bm{x}, \\
	a_2\left(u_h^{s,N}, w_h\right) & =\int_{\Omega_R}\left(\nabla u_h^{s,N} \cdot \nabla \overline{w}_h-\kappa^2 u_h^{s,N} \overline{w}_h\right) \text{d} \bm{x}, \\
	a_3(u_h^N, v_h) & =\int_{\Gamma}\left(\mu\nabla_{\Gamma} u_h^N \cdot \nabla_{\Gamma} \overline{v}_h+\gamma u_h^N \overline{v}_h\right) \text{d}s, \\
	b^N\left(u_h^{s,N}, w_h\right) & =-\int_{\partial B_R}\mathscr{T}_N u_h^{s,N} \overline{w}_h \text{d} s.
\end{align*}

Since the finite element space $\mathcal{H}_h$ satisfies the standard approximation property\cite{KCDQ15}, there exist constants $N_0>0$ and $h_0>0$ such that for all $0<h \leq h_0$ and $N \geq N_0$, the following inf-sup condition holds
\begin{equation}\label{BBL}
	\sup_{0 \neq \bm{V}_h \in \mathcal{H}_{\Gamma,h}} \frac{\left|A^N(\bm{U}_h^N,\bm{V}_h) \right|}{\|\bm{V}_h\|_{\mathcal{H}^1(\Omega;\Gamma)}} \gtrsim \|\bm{U}_h^N\|_{\mathcal{H}^1(\Omega;\Gamma)},
	\quad ~\forall \bm{U}_h^N \in \mathcal{H}_{\Gamma,h}.
\end{equation}

\subsection{A priori error}
This subsection is devoted to the a priori error estimates consisting of the effects
of both the finite element discretization and the truncation of DtN map. Firstly, we give the a priori error estimates measured in $\mathcal{H}^1$-norm.

\begin{theorem}\label{H1 error}
	Let $\bm{U}$ and $\bm{U}_h^N$ be the solutions of (\ref{variational problem}) and (\ref{varationalFEM}), respectively.
	Suppose that $\bm{U} \in \mathcal{H}^2(\Omega;\Gamma)$. Then there exist constants $h_0>0$ and $N_0>0$ such that for any $0<h \leq h_0$ and $N \geq N_0$, the following estimate holds
	\begin{equation*}
		\left\|\bm{U}-\bm{U}_h^N\right\|_{\mathcal{H}^1(\Omega;\Gamma)} \lesssim \left(h+q^N\right)\|\bm{U}\|_{\mathcal{H}^2(\Omega;\Gamma)}.
	\end{equation*}
\end{theorem}

\begin{proof}
	Similarly to the argument in \cite{GYX17}, one can obtain the following estimate
	\begin{equation}\label{cea}
		\left\|\bm{U}-\bm{U}_h^N\right\|_{\mathcal{H}^1(\Omega;\Gamma)} \lesssim \left\{\inf _{\widetilde{\bm{V}}_h=(\widetilde{v}_h,\widetilde{w}_h) \in \mathcal{H}_{h},\widetilde{v}_h - \widetilde{w}_h|_{\Gamma} = Q^h u^i}\left\|\bm{U}-\widetilde{\bm{V}}_h\right\|_{\mathcal{H}^1(\Omega;\Gamma)}+\sup _{0 \neq w_h \in X_{h,e}} \frac{\left|b\left(u^s, w_h\right)-b^N\left(u^s, w_h\right)\right|}{\left\|w_h\right\|_{H^1\left(\Omega_R\right)}}\right\},
	\end{equation}
	which is similar to the well-known C\'{e}a's Lemma and is established by the discrete BBL condition (\ref{BBL}). It follows from the approximation property of the finite element space $\mathcal{H}_h$ in \cite{KCDQ15,GYX17} that 
	\begin{equation}\label{approx}
		\inf _{\widetilde{\bm{V}}_h=(\widetilde{v}_h,\widetilde{w}_h) \in \mathcal{H}_{h},\widetilde{v}_h - \widetilde{w}_h|_{\Gamma} = Q^h u^i}\left\|\bm{U}-\widetilde{\bm{V}}_h\right\|_{\mathcal{H}^1(\Omega;\Gamma)} \lesssim h\|\bm{U}\|_{\mathcal{H}^2(\Omega;\Gamma)}.
	\end{equation}
	In addition, following the argument in \cite{XY21}, there holds
	\begin{align}
		\sup _{0 \neq w_h \in X_{h,e}} \frac{\left|b\left(u^s, w_h\right)-b^N\left(u^s, w_h\right)\right|}{\left\|w_h\right\|_{H^1\left(\Omega_R\right)}} \lesssim q^N\|u^s\|_{H^2\left(\Omega_R\right)}. \label{DtN error}
	\end{align}
	The proof is hence completed by a combination of (\ref{approx}) and (\ref{DtN error}).
\end{proof}

\subsection{A posteriori error analysis}\label{a posteriori}

It is worth noting that in Theorem \ref{H1 error}, the solution $\bm{U}$ is assumed to at least belong to $\mathcal{H}^2(\Omega;\Gamma)$, which, by regularity arguments, holds for smooth boundaries. However, for non-smooth boundaries, this regularity assumption $\bm{U} \in \mathcal{H}^2(\Omega;\Gamma)$ may no longer be valid. Moreover, the second order boundary condition can be regarded as two second-order equations defined on the boundary, which makes the error on the boundary non-negligible. In such cases, adaptive techniques can be applied to improve numerical performance.

To begin with, we define the a posteriori error indicator of the problem (\ref{varationalN}), which is 
the fundamental component of the adaptive finite element method.
Let $\partial T$ be the set of all edges of $T$. For
any edge $e \in \partial T$, denote its length by $h_e$. For $T \in \mathcal{M}_{h,i}$ and $T \in \mathcal{M}_{h,e}$, denote the jump residual across the edge $e$ of $T$ by $J_{e,i}$ and $J_{e,e}$, respectively.
For any interior edge $e$ which is the common side of $T_1,~ T_2\in  \mathcal{M}_{h,i}$, define the jump residual across $e$ as 
\begin{equation*}
	J_{e,i}=-\left(\nabla u_h^N|_{T_1} \cdot \bm{n}_1+\nabla u_h^N|_{T_2} \cdot \bm{n}_2 \right),
\end{equation*}
where $\bm{n}_j$ is the unit outward normal vector to the boundary of $T_j,~j=1,2$.
For any interior edge $e$ which is the common side of $T_1,~ T_2\in  \mathcal{M}_{h,e}$, define the jump residual across $e$ as 
\begin{equation*}
	J_{e,e}=-\left(\nabla u_h^{s,N}|_{T_1} \cdot \bm{n}_1+\nabla u_h^{s,N}|_{T_2} \cdot \bm{n}_2 \right),
\end{equation*}
where $\bm{n}_j$ is the unit outward normal vector to the boundary of $T_j,~j=1,2$. For any
boundary edge $e \in \partial B_R$, define the jump residual  across $e$ as
\begin{equation*}
	J_{e,e}=2\left(\mathscr{T}_N u_h^{s,N}-\nabla u_h^{s,N} \cdot \hat{\bm{n}}\right),
\end{equation*}
where $\hat{\bm{n}}$ is the unit outward normal to $ \partial B_R$.

For $T \in \mathcal{M}_{h,i}$ and $T \in \mathcal{M}_{h,e}$, denote the respective local error estimators by $\eta_{T,i}$ and
$\eta_{T,e}$ as
\begin{align}
	&\eta_{T,i}=h_T\left\| \Delta u_h^N+\kappa^2n_{r}u_h^{N}\right\|_{L^2(T)}+
	\left( \frac{1}{2} \sum_{e \in \partial T \setminus \Gamma} h_e\| J_{e,i}\|_{L^2(e)}^2
	\right)^{1/2},\label{estimator2}\\
	&\eta_{T,e}=h_T\left\| \Delta u_h^{s,N}+\kappa^2 u_h^{s,N}\right\|_{L^2(T)}+
	\left( \frac{1}{2} \sum_{e \in \partial T \setminus  \Gamma} h_e\| J_{e,e}\|_{L^2(e)}^2
	\right)^{1/2}.\label{estimator1}
\end{align}
For any $S \in \mathcal{S}_h$, the local error estimator $\eta_{S}$ is defined by
\begin{align}\label{estimator 2}
	\eta_S=&h_e\left\|\mu\Delta_{\Gamma}u_h^N-\gamma u_h^N- \frac{\partial u_h^N}{\partial \bm{\nu}}+\frac{\partial u_h^{s,N}}{\partial \bm{\nu}}+\frac{\partial u^i}{\partial \bm{\nu}} \right\|_{L^2(S)}+\left(\frac{1}{2} \sum_{\bm{x} \in \partial S}h_e \left|J_{\bm{x}}\right|^2\right)^{1/2}
\end{align}
with 
\begin{align*}
	J_{\bm{x}}=-\mu\left(\nabla_{\Gamma}u_h^N \cdot \bm{n}_{\partial S_1}+\nabla_{\Gamma}u_h^N\cdot \bm{n}_{\partial S_2}\right),
\end{align*}
where $\bm{n}_{\partial S_j}$ is the unit outer normal vector of  $\partial S_j, j=1,2$.

Since the energy error contains the $L^2$ error term, a duality argument is needed to estimate the $L^2$ error in the a posteriori error analysis.
Denote the error by $\bm{\Psi}=(\xi,\zeta)$, where
\[
\xi:= u-u_h^{N},
\qquad
\zeta:= u^s-u_h^{s,N}.
\]
Corresponding to the original scattering problem, we introduce a dual problem:
Find $\bm{\Phi}=(\psi,\varphi) \in \mathcal{H}_{\Gamma}^1(\Omega;\Gamma)$ such that
\begin{equation}\label{dual}
	A(\bm{V},\bm{\Phi})
	=
	(\bm{V},\bm{\Psi})_{L^2(\Omega;\Gamma)},
	\qquad
	\forall \bm{V}\in \mathcal{H}_{\Gamma}^1(\Omega;\Gamma).
\end{equation}
One can verify that $\bm{\Phi}$ is the weak solution to the following boundary value problem
\begin{align*}
	\triangle \psi + \kappa^2\overline{n_{r}} \psi = -\xi
	&\quad  \text{in} ~\Omega_i, \\
	\triangle \varphi + \kappa^2 \varphi = -\zeta
	&\quad \text{in}~ \Omega_R, \\
	\varphi =  \psi
	&\quad  \text{on}~ \bigcup_{j=1}^{N_{\Gamma}}\Gamma_j, \\
	\frac{\partial \psi}{\partial \bm{\nu}}
	-\overline{\mu} \Delta_{\Gamma} \psi
	+\overline{\gamma} \psi
	-\frac{\partial \varphi}{\partial \bm{\nu}}
	= \xi
	&\quad \text{on}~ \bigcup_{j=1}^{N_{\Gamma}}\Gamma_j, \\
	\nabla_{\Gamma}\psi|_{\Gamma_j}\cdot\bm{n}_{\partial\Gamma_j}
	+\nabla_{\Gamma}\psi|_{\Gamma_k}\cdot\bm{n}_{\partial\Gamma_k}=0
	&\quad\text{on}~
	\partial\Gamma_j\cap\partial\Gamma_k,\\
	\frac{\partial  \varphi}{\partial r}
	=
	\mathscr{T}^* \varphi
	&\quad \text{on}~ \partial B_R,
\end{align*}
where the adjoint operator $\mathscr{T}^*$ is defined as
\begin{equation*}
	(\mathscr{T}^*\varphi)(R,\theta)
	=
	\sum_{n \in \mathbb{Z}}
	\overline{
		\frac{\kappa H^{(1)\prime}_{n}(\kappa R)}
		{H^{(1)}_{n}(\kappa R)}
	}
	\hat{\varphi}_n(R) e^{\mathrm{i}n\theta}.
\end{equation*}
Similarly to the proof as that for the original scattering problem
(\ref{variational problem}), the dual problem (\ref{dual}) has a unique weak solution and satisfies the following stability estimate
\begin{equation}\label{regular2}
	\|\bm{\Phi}\|_{\mathcal{H}^1(\Omega;\Gamma)} \lesssim \|\bm{\Psi} \|_{L^2(\Omega;\Gamma)}.
\end{equation}


Combining the the stability estimate of the lifting and the triangle inequality, we obtain
\begin{align*}
	\|\bm{U} \|_{\mathcal{H}^1(\Omega;\Gamma)} \lesssim\left( \left\|\frac{\partial u^i}{\partial \bm{\nu}} \right\|_{H^{-1/2}(\Gamma)}+\left\| u^i \right\|_{H^{1/2}(\Gamma)}\right).
\end{align*}
Since $H^{-1/2}(\Gamma)$ is not computable in the a posteriori error estimate, we additionally assume that $\partial u^i/\partial \bm{\nu} \in L^{2}(\Gamma)$ throughout the remainder of this subsection, which further yields that
\begin{align}\label{regular1}
	\|\bm{U} \|_{\mathcal{H}^1(\Omega;\Gamma)} \lesssim \left( \left\|\frac{\partial u^i}{\partial \bm{\nu}} \right\|_{L^{2}(\Gamma)}+\left\| u^i \right\|_{H^{1/2}(\Gamma)}\right).
\end{align}

Let $\chi_h^e\in H^1(\Omega_R)$ be a lifting of $u^i-Q_hu^i$ such that $\chi_h^e=u^i-Q_hu^i$ on $\Gamma$ and 
$\chi_h^e=0$ on $\partial B_R$ satisfying
\begin{equation}\label{lifting}
	\|\chi_h^e\|_{H^1(\Omega_R)}
	\lesssim
	\|u^i-Q_hu^i\|_{H^{1/2}(\Gamma)}.
\end{equation}
Then we have $\boldsymbol{E}:=(\xi,\zeta+\chi_h^e)\in H_\Gamma^1(\Omega;\Gamma).$
To facilitate the convenience of the a posteriori error analysis, a weighted
$\interleave \cdot\interleave_{\mathcal{H}^1(\Omega;\Gamma)}$ norm is introduced, which is defined by
\begin{align*}
	\interleave \bm{U}\interleave_{\mathcal{H}^1(\Omega;\Gamma)}^2
	={}&
	\int_{\Omega_i}\left(|\nabla u|^2 + |u|^2\right) \mathrm{d}\bm{x}
	+
	\int_{\Omega_R}\left( |\nabla u^s|^2 + |u^s|^2 \right) \mathrm{d}\bm{x}+
	\int_{\Gamma}
	\left(
	\Re(\mu) \left|\nabla_{\Gamma} u \right|^2+|u|^2
	\right)
	\mathrm{d}s
\end{align*}
and is equivalent to the standard $\|\cdot\|_{\mathcal{H}^1(\Omega;\Gamma)}$ norm.
By direct expansion of $A(\boldsymbol{\Psi},\boldsymbol{E})$, the error can be expressed in the weighted
$H^1$-norm as
\begin{align}
	\interleave\boldsymbol{E}\interleave_{\mathcal{H}^1(\Omega;\Gamma)}^2
	=&
	\Re\left(
	A(\boldsymbol{\Psi},\boldsymbol{E})
	+
	\langle (\mathscr{T}-\mathscr{T}_N)\zeta,\zeta+\chi_h^e\rangle_{\partial B_R}
	\right)
	+
	\Re\langle \mathscr{T}_N\zeta,\zeta\rangle_{\partial B_R}
	\nonumber
	\\
	&+
	\Re (\kappa^2 n_{r}+1) \|\xi\|_{L^2(\Omega_i)}^2 
	+
	(\kappa^2+1)\|\zeta+\chi_h^e\|_{L^2(\Omega_R)}^2+
	\Re(1-\gamma)\|\xi\|_{L^2(\Gamma)}^2 \nonumber\\
	&+
	\Re a_2(\chi_h^e,\zeta+\chi_h^e).
	\label{H1}
\end{align}
Indeed, since $\zeta=(\zeta+\chi_h^e)-\chi_h^e$ and $\chi_h^e=0$ on $\partial B_R$, we have
\[
\begin{aligned}
	A(\boldsymbol{\Psi},\boldsymbol{E})
	={}&
	a_1(\xi,\xi)
	+
	a_2(\zeta+\chi_h^e,\zeta+\chi_h^e)
	-
	a_2(\chi_h^e,\zeta+\chi_h^e)+
	a_3(\xi,\xi)
	-
	\langle \mathscr{T}\zeta,\zeta\rangle_{\partial B_R}.
\end{aligned}
\]
Adding
$\langle (\mathscr{T}-\mathscr{T}_N)\zeta,\zeta+\chi_h^e\rangle_{\partial B_R}$
to both sides of the above equation and rearranging the terms yields
(\ref{H1}), where we used $\chi_h^e=0$ on $\partial B_R$.
Similarly, since $\boldsymbol{E}\in H_\Gamma^1(\Omega;\Gamma)$, the dual problem
(\ref{dual}) gives
\[
A(\boldsymbol{E},\boldsymbol{\Phi})
=
(\boldsymbol{E},\boldsymbol{\Psi})_{L^2(\Omega;\Gamma)}.
\]
Indeed, since $\boldsymbol{E}=\boldsymbol{\Psi}+(0,\chi_h^e)$, we have
\begin{equation*}
	A(\boldsymbol{E},\boldsymbol{\Phi})
	=
	A(\boldsymbol{\Psi},\boldsymbol{\Phi})
	+
	a_2(\chi_h^e,\phi),
\end{equation*}
where the term $b(\chi_h^e,\phi)$ vanishes due to $\chi_h^e=0$ on $\partial B_R$.
Moreover, we have
\begin{equation*}
	(\boldsymbol{E},\boldsymbol{\Psi})_{L^2(\Omega;\Gamma)}
	=
	\|\boldsymbol{\Psi}\|_{L^2(\Omega;\Gamma)}^2
	+
	(\chi_h^e,\zeta)_{L^2(\Omega_R)}.
\end{equation*}
Combining the above two identities gives the $L^2$-error as
\begin{align}
	\|\boldsymbol{\Psi}\|_{L^2(\Omega;\Gamma)}^2
	=&
	A(\boldsymbol{\Psi},\boldsymbol{\Phi})
	+
	\langle (\mathscr{T}-\mathscr{T}_N)\zeta,\phi\rangle_{\partial B_R}
	-
	\langle (\mathscr{T}-\mathscr{T}_N)\zeta,\phi\rangle_{\partial B_R}\nonumber\\
	&+
	a_2(\chi_h^e,\phi)
	-
	(\chi_h^e,\zeta)_{L^2(\Omega_R)}.
	\label{L2}
\end{align}
In addition, for any $\bm{V} \in \mathcal{H}_{\Gamma}^1(\Omega;\Gamma)$  and $\bm{V}_h\in \mathcal{H}_{\Gamma,h}$, there holds
\begin{align}\label{error}
	A(\bm{\Psi},\bm{V})+\langle(\mathscr{T}-\mathscr{T}_N)\zeta,w\rangle_{\partial B_R}
	&=\ell(\bm{V}-\bm{V}_h)-A^N\left(\bm{U}_h^N,\bm{V}-\bm{V}_h \right)+\langle(\mathscr{T}-\mathscr{T}_N)u^s,w\rangle_{\partial B_R}.
\end{align}

The Lemma \ref{hatp} plays a key role in proving the exponential decay of the truncation error of the DtN operator.
We have omitted the detailed steps here for brevity and recommend readers to \cite{JLLZ17}.
\begin{lemma}\label{hatp}
	Let $\bm{U}=(u,u^s)$ be the solution to (\ref{variational problem}). Then we have
	\begin{equation*}
		\left|\hat{u}_n^s(R)\right| \lesssim q^{|n|}|\hat{u}_n^s(\tilde{R})|.
	\end{equation*}
\end{lemma}

\begin{lemma}\label{errJandJN}
	Let $\bm{\Phi}=(\psi,\varphi)$ be the solution to the dual problem (\ref{dual}). There holds
	\begin{equation*}
		\left|\langle(\mathscr{T}-\mathscr{T}_N)\zeta, \varphi \rangle_{\partial B_R} \right| \lesssim N^{-2} \|\zeta \|_{H^1(\Omega_R)}^2.
	\end{equation*}
\end{lemma}

The following Lemma gives an upper bound estimate of (\ref{error}).

\begin{lemma}\label{estimate}
	For any $\bm{V} \in \mathcal{H}_{\Gamma}^1(\Omega;\Gamma)$, there holds
	\begin{align*}
		&\quad \left| A(\bm{\Psi},\bm{V})+\langle(\mathscr{T}-\mathscr{T}_N)\zeta,w\rangle_{\partial B_R}\right|\\
		&\lesssim\left( \left( \sum_{T \in \mathcal{M}_{h,i}} \eta_{T,i}^2 + \sum_{T \in \mathcal{M}_{h,e}} \eta_{T,e}^2+\sum_{S \in \mathcal{S}_{h}} \eta_{S}^2
		\right)^{1/2}+ q^N\left( \left\|\frac{\partial u^i}{\partial \bm{\nu}} \right\|_{L^{2}(\Gamma)}+\left\| u^i \right\|_{H^{1/2}(\Gamma)}\right)
		\right)\| \bm{V}\|_{\mathcal{H}^1(\Omega;\Gamma)}.
	\end{align*}
	
\end{lemma}
\begin{proof}
	By (\ref{error}), we are ready to get
	\begin{equation*}
		A(\bm{\Psi},\bm{V})+\langle(\mathscr{T}-\mathscr{T}_N)\zeta,w\rangle_{\partial B_R}=J_1+J_2.
	\end{equation*}
	Here 	
	\begin{align*}
		&J_1=\ell(\bm{V}-\bm{V}_h)-A^N\left(\bm{U}_h^N,\bm{V}-\bm{V}_h \right),\\
		&J_2=\langle(\mathscr{T}-\mathscr{T}_N)u^s,w\rangle_{\partial B_R},
	\end{align*}
	where $\bm{V}_h=(v_h,w_h) \in \mathcal{H}_{\Gamma,h}$.
	It follows from (\ref{varationalFEM}) that
	\begin{align*}
		J_1=& \sum_{T \in \mathcal{M}_{h,i}}\left(\int_{T} 
		\left(-\nabla u_h^N \cdot \nabla(\overline{v}-\overline{v}_h) +\kappa^2n_{r} u_h^N(\overline{v}-\overline{v}_h)\right) \text{d}\bm{x}\right)\\
		&+ \sum_{T \in \mathcal{M}_{h,e}}\left( \int_{T} 
		\left(-\nabla u_h^{s,N} \cdot \nabla(\overline{w}-\overline{w}_h) +\kappa^2 u_h^{s,N}(\overline{w}-\overline{w}_h)\right) \text{d}\bm{x} \right.\\
		&\qquad\qquad\quad \left.+\sum_{e \in \partial T \cap \Gamma} 
		\int_{e} \frac{\partial u^i}{\partial \bm{\nu}} (\overline{w}-\overline{w}_h) \textup{d} s
		+ \sum_{e \in \partial T \cap \partial B_R} \int_{e} \mathscr{T}_N u_h^{s,N}(\overline{w}-\overline{w}_h)\text{d}s \right).\\
		&+\sum_{S \in \mathcal{S}_h}\left(
		\int_{S} \left(-\mu \nabla_{\Gamma} u_h^N \cdot \nabla_{\Gamma} (\overline{v}-\overline{v}_h)-\gamma u_h^N (\overline{v}-\overline{v}_h)\right) \textup{d} s 	\right)\\
	\end{align*}
	By using the integration by parts and (\ref{integration by parts}), one can get
	\begin{align*}
		J_1&= \sum_{T \in \mathcal{M}_{h,i}}\left(\int_T
		\left(\Delta u_h^N+\kappa^2n_{r}u_h^N \right)\cdot(\overline{v}-\overline{v}_h) \text{d}\bm{x}- \sum_{e \in \partial T \setminus \Gamma}
		\int_{e} \nabla u_h^N \cdot \bm{n} (\overline{v}-\overline{v}_h) \text{d}s\right)\\
		&\quad+ \sum_{T \in \mathcal{M}_{h,e}}\left( \int_{T} 
		\left(\Delta u_h^{s,N}  +\kappa^2 u_h^{s,N}\right)(\overline{w}-\overline{w}_h) \text{d}\bm{x}
		- \sum_{e \in \partial T \setminus \Gamma}
		\int_{e} \nabla u_h^{s,N} \cdot \bm{n} (\overline{w}-\overline{w}_h)
		\text{d}s\right.\\
		&\left. \qquad\qquad\qquad+ \sum_{e \in \partial T \cap \partial B_R} \int_{e} \mathscr{T}_N u_h^{s,N}(\overline{w}-\overline{w}_h)\text{d}s \right)\\
		&\quad+ \sum_{S \in \mathcal{S}_h}
		\left( \int_S \left(\mu\Delta_{\Gamma} u_h^N-\gamma u_h^N -\frac{\partial u_h^N }{\partial \bm{\nu}}+\frac{\partial u_h^{s,N} }{\partial \bm{\nu}}+\frac{\partial u^i }{\partial \bm{\nu}}\right)
		(\overline{v}-\overline{v}_h) \textup{d} s \right.\\
		&\left. \qquad\qquad\qquad -\sum_{\bm{x} \in \partial S}\mu \nabla_{\Gamma} u_h^N(\bm{x}) \cdot \bm{n}_{\partial S} (\overline{v}(\bm{x})-\overline{v}_h(\bm{x}))  \right)\\
		&= \sum_{T \in \mathcal{M}_{h,i}}\left(\int_T
		(\Delta u_h^{N}+\kappa^2n_{r}u_h^{N}) (\overline{v}-\overline{v}_h) \text{d}\bm{x}  +   \sum_{e \in \partial T \setminus \Gamma} \frac{1}{2}\int_{e}J_{e,i}(\overline{v}-\overline{v}_h)  \text{d}s\right)\\
		&\qquad+ \sum_{T \in \mathcal{M}_{h,e}}\left( \int_{T} 
		(\Delta u_h^{s,N}+\kappa^2 u_h^{s,N}) (\overline{w}-\overline{w}_h) \text{d}\bm{x} +   \sum_{e \in \partial T \setminus \Gamma} \frac{1}{2}\int_{e}J_{e,e}(\overline{w}-\overline{w}_h)  \text{d}s \right)\\
		&\qquad+ \sum_{S \in \mathcal{S}_h} \left(  \int_{S}
		\left(\mu\Delta_{\Gamma} u_h^N-\gamma u_h^N -\frac{\partial u_h^N }{\partial \bm{\nu}}+\frac{\partial u_h^{s,N} }{\partial \bm{\nu}}+\frac{\partial u^i }{\partial \bm{\nu}} \right)
		(\overline{v}-\overline{v}_h) \textup{d} s + \frac{1}{2} \sum_{\bm{x} \in \partial S} J_{\bm{x}} (\overline{v}(\bm{x})-\overline{v}_h(\bm{x})) \right)
	\end{align*}
	
	Let $v_h=\Pi_h v$ and $w_h=\Pi_h w$, where $\Pi_h$ is the Scott-Zhang \cite{SZ90} interpolation operator with the following interpolation estimates
	\begin{align*}
		&\|v-\Pi_h v \|_{L^2(T)} \lesssim h_{K} \|\nabla v\|_{L^2(\widetilde{K})},\quad
		\|v-\Pi_h v \|_{L^2(e)} \lesssim h_{e}^{1/2} \| v\|_{H^1(\widetilde{K}_e)},\\
		&\|w-\Pi_h w \|_{L^2(T)} \lesssim h_{K} \|\nabla w\|_{L^2(\widetilde{K})},\quad
		\|w-\Pi_h w \|_{L^2(e)} \lesssim h_{e}^{1/2} \| w\|_{H^1(\widetilde{K}_e)}.
	\end{align*}
	Here, $\widetilde{K}$ and $\widetilde{K}_e$
	are the union of all the elements in $\mathcal{M}_{h,i} \bigcup \mathcal{M}_{h,e}$, which have nonempty intersection with
	the element $K$ and the side $e$, respectively. Besides, the above interpolation estimates can be extended to the boundary case 
	\begin{align*}
		\left\|v-\Pi_h v\right\|_{L^2\left(e\right)}  \lesssim h_e\left\|\nabla_{\Gamma} v\right\|_{L^2\left(\widetilde{e}\right)},\quad
		|v(\bm{x})-\Pi_h v(\bm{x}) | \lesssim h_{e}^{1/2} \| \nabla_{\Gamma} v\|_{L^2(\widetilde{\bm{x}})},
	\end{align*}
	where $\widetilde{e}$ and $\widetilde{\bm{x}}$ are the union of all the elements in $\mathcal{S}_{h}$ having nonempty intersection with
	the edge $e$ and point $\bm{x}$; see also \cite{AFFKP15,AFKPP13,EM18}.
	It follows from the Cauchy-Schwarz inequality and the above quasi-interpolation estimates that
	{\small
		\begin{align*}
			|J_1| &\lesssim   \sum_{T \in \mathcal{M}_{h,i}}
			\left(h_T\left\| \Delta u_h^{N}+\kappa^2n_{r}u_h^{N}\right\|_{L^2(T)}
			\|\nabla v\|_{L^2{(\widetilde{K})}}+
			\sum_{e \in \partial T} \frac{1}{2}h_e^{1/2}\| J_{e,i}\|_{L^2(e)}\|v\|_{H^1{(\widetilde{K}_e)}}	
			\right)\\
			&\quad + \sum_{T \in \mathcal{M}_{h,e}} 
			\left(h_T\left\| \Delta u_h^{s,N}+\kappa^2u_h^{s,N}\right\|_{L^2(T)}
			\|\nabla w \|_{L^2(\widetilde{K})}+
			\sum_{e \in \partial T} \frac{1}{2}h_e^{1/2}\| J_{e,e}\|_{L^2(e)} \|w\|_{H^1{(\widetilde{K}_e)}}	
			\right)\\
			&\quad +\sum_{S \in \mathcal{S}_{h}}\left(
			h_e\left\|\mu\Delta_{\Gamma} u_h^N-\gamma u_h^N -\frac{\partial u_h^N }{\partial \bm{\nu}}+\frac{\partial u_h^{s,N} }{\partial \bm{\nu}}+\frac{\partial u^i }{\partial \bm{\nu}}\right\|_{L^2(S)}
			\|\nabla_{\Gamma} v\|_{L^2{(\widetilde{e})}}
			+ \sum_{\bm{x} \in \partial S} \frac{1}{2}h_e^{1/2}J_{\bm{x}} 
			\|\nabla_{\Gamma} v\|_{L^2{(\widetilde{\bm{x}})}}\right)\\
			&\lesssim   \sum_{T \in \mathcal{M}_{h,i}}
			\left(h_T\left\| \Delta u_h^{N}+\kappa^2n_{r}u_h^{N}\right\|_{L^2(T)}+
			\left( \sum_{e \in \partial T}  \frac{1}{2}h_e\| J_{e,i}\|_{L^2(e)}^2
			\right)^{1/2}
			\right)\|v\|_{H^1{(\Omega_i)}}\\
			&\quad +
			\sum_{T \in \mathcal{M}_{h,e}} 
			\left(h_T\left\| \Delta u_h^{s,N}+\kappa^2u_h^{s,N}\right\|_{L^2(T)}+
			\left(  \sum_{e \in \partial T}\frac{1}{2} h_e\| J_{e,e}\|_{L^2(e)}^2
			\right)^{1/2}
			\right)\|w\|_{H^1{(\Omega_R)}}\\
			&\quad +\sum_{S \in \mathcal{S}_{h}} \left(
			h_e\left\|\mu\Delta_{\Gamma} u_h^N-\gamma u_h^N -\frac{\partial u_h^N }{\partial \bm{\nu}}+\frac{\partial u_h^{s,N} }{\partial \bm{\nu}}+\frac{\partial u^i }{\partial \bm{\nu}} \right\|_{L^2(S)} +
			\left( \sum_{\bm{x} \in \partial S} \frac{1}{2}h_e\left|J_{\bm{x}}\right|^2\right)^{1/2} \right)\|v\|_{H^1{(\Gamma)}}.
	\end{align*}}
	By (\ref{estimator2}) and (\ref{estimator1}), we have
	\begin{align*}
		|J_1|
		&\lesssim \left( \sum_{T \in \mathcal{M}_{h,i}} \eta_{T,i}^2 +  \sum_{T \in \mathcal{M}_{h,e}} \eta_{T,e}^2+\sum_{S \in \mathcal{S}_{h}} \eta_{S}^2
		\right)^{1/2} \|\bm{V} \|_{\mathcal{H}^1(\Omega;\Gamma)}.
	\end{align*}
	
	The remain work is to estimate $J_2$. 	It follows from Lemma \ref{hatp} and Lemma \ref{trace}   that
	\begin{align*}
		|J_2| 
		\lesssim q^N\| u^s \|_{H^1(\Omega_R)} 
		\| w \|_{H^1(\Omega_R)}. 
	\end{align*}	
	Using the stability estimate (\ref{regular1}), one has
	\begin{align*}
		|J_2| \lesssim q^N \|\bm{U}\|_{\mathcal{H}^1(\Omega;\Gamma)} \|\bm{V}\|_{\mathcal{H}^1(\Omega;\Gamma)} \lesssim q^N\left( \left\|\frac{\partial u^i}{\partial \bm{\nu}} \right\|_{L^{2}(\Gamma)}+\left\| u^i \right\|_{H^{1/2}(\Gamma)}\right)\|\bm{V}\|_{\mathcal{H}^1(\Omega;\Gamma)}.
	\end{align*}
	
	Combining the respective estimates of $J_1$ and $J_2$, we are ready to get
	\begin{align*}
		|J_1+J_2| \lesssim \left( \left(  \sum_{T \in \mathcal{M}_{h,i}} \eta_{T,i}^2+ \sum_{T \in \mathcal{M}_{h,e}} \eta_{T,e}^2+\sum_{S \in \mathcal{S}_{h}} \eta_{S}^2 \right)^{1/2}+ q^N\left( \left\|\frac{\partial u^i}{\partial \bm{\nu}} \right\|_{L^{2}(\Gamma)}+\left\| u^i \right\|_{H^{1/2}(\Gamma)}\right)
		\right)\| \bm{V}\|_{\mathcal{H}^1(\Omega;\Gamma)},
	\end{align*}
	which completes the proof.
\end{proof}
With the previous preparation, we are ready to present the a posteriori error estimate now.

\begin{theorem}\label{posterior estimate}
	Let $\boldsymbol{U}$ and $\boldsymbol{U}_h^N$ be the solutions of
	(\ref{variational problem}) and (\ref{varationalFEM}), respectively.
	Then there exists a positive integer $N_0$ independent of $h$ such that for
	any $N>N_0$, the following a posteriori error estimate holds:
	\begin{align*}
		\|\boldsymbol{U}-\boldsymbol{U}_h^N\|_{\mathcal{H}^1(\Omega;\Gamma)}
		\lesssim&
		\left(
		\sum_{T\in M_{h,i}}\eta_{T,i}^2
		+
		\sum_{T\in M_{h,e}}\eta_{T,e}^2
		+
		\sum_{S\in \mathcal{S}_h}\eta_S^2
		\right)^{1/2}\\
		&+
		q^N
		\left( \left\|\frac{\partial u^i}{\partial \bm{\nu}} \right\|_{L^{2}(\Gamma)}+\left\| u^i \right\|_{H^{1/2}(\Gamma)}\right)
		+
		\|u^i-Q_hu^i\|_{H^{1/2}(\Gamma)} .
	\end{align*}
\end{theorem}

\begin{proof}
	It was shown in \cite{JLLZ17} that
	\[
	\Re\langle \mathscr{T}_N\zeta,\zeta\rangle_{\partial B_R}\le 0.
	\]
	It follows from (\ref{H1}) and Lemma \ref{estimate} with
	$\boldsymbol{V}=\boldsymbol{E}$ that
	\begin{align*}
		\|\boldsymbol{E}\|_{\mathcal{H}^1(\Omega;\Gamma)}^2
		\lesssim&
		\left[
		\left(
		\sum_{T\in M_{h,i}}\eta_{T,i}^2
		+
		\sum_{T\in M_{h,e}}\eta_{T,e}^2
		+
		\sum_{S\in \mathcal{S}_h}\eta_S^2
		\right)^{1/2}
		+
		q^N
		\left( \left\|\frac{\partial u^i}{\partial \bm{\nu}} \right\|_{L^{2}(\Gamma)}+\left\| u^i \right\|_{H^{1/2}(\Gamma)}\right)
		\right]
		\|\boldsymbol{E}\|_{\mathcal{H}^1(\Omega;\Gamma)}
		\\
		&+
		|a_2(\chi_h^e,\zeta+\chi_h^e)|
		+
		\|\boldsymbol{\Psi}\|_{L^2(\Omega;\Gamma)}^2
		+
		\|\chi_h^e\|_{H^1(\Omega_R)}^2
	\end{align*}
	which further follows from the boundness of $a_2(\cdot,\cdot)$ and the lifting estimate (\ref{lifting}) that
	{\footnotesize
		\begin{align}
			\|\boldsymbol{E}\|_{\mathcal{H}^1(\Omega;\Gamma)}^2
			\lesssim&
			\left[
			\left(
			\sum_{T\in M_{h,i}}\eta_{T,i}^2
			+
			\sum_{T\in M_{h,e}}\eta_{T,e}^2
			+
			\sum_{S\in \mathcal{S}_h}\eta_S^2
			\right)^{1/2}
			+
			q^N
			\left( \left\|\frac{\partial u^i}{\partial \bm{\nu}} \right\|_{L^{2}(\Gamma)}+\left\| u^i \right\|_{H^{1/2}(\Gamma)}\right)
			+
			\|u^i-Q_hu^i\|_{H^{1/2}(\Gamma)}
			\right]
			\|\boldsymbol{E}\|_{\mathcal{H}^1(\Omega;\Gamma)}
			\nonumber
			\\
			&+
			\|\boldsymbol{\Psi}\|_{L^2(\Omega;\Gamma)}^2
			+
			\|u^i-Q_hu^i\|_{H^{1/2}(\Gamma)}^2,
			\label{h1err}
	\end{align}}
	
	Next we estimate the $L^2$-error. By (\ref{L2}), Lemma \ref{estimate} with
	$\boldsymbol{V}=\boldsymbol{\Phi}$,  we obtain
	\[
	\begin{aligned}
		\|\boldsymbol{\Psi}\|_{L^2(\Omega;\Gamma)}^2
		\lesssim&
		\left[
		\left(
		\sum_{T\in M_{h,i}}\eta_{T,i}^2
		+
		\sum_{T\in M_{h,e}}\eta_{T,e}^2
		+
		\sum_{S\in \mathcal{S}_h}\eta_S^2
		\right)^{1/2}
		+
		q^N
		\left( \left\|\frac{\partial u^i}{\partial \bm{\nu}} \right\|_{L^{2}(\Gamma)}+\left\| u^i \right\|_{H^{1/2}(\Gamma)}\right)
		\right]
		\|\boldsymbol{\Phi}\|_{\mathcal{H}^1(\Omega;\Gamma)}
		\\
		&+
		\left|
		\langle(\mathscr{T}-\mathscr{T}_N)\zeta,\phi\rangle_{\partial B_R}
		\right|
		+
		|a_2(\chi_h^e,\phi)|
		+
		|(\chi_h^e,\zeta)_{L^2(\Omega_R)}| .
	\end{aligned}
	\]
	Using (\ref{regular2})
	and (\ref{lifting}),
	we have
	\[
	|a_2(\chi_h^e,\phi)|
	+
	|(\chi_h^e,\zeta)_{L^2(\Omega_R)}|
	\lesssim
	\|u^i-Q_hu^i\|_{H^{1/2}(\Gamma)}
	\|\boldsymbol{\Psi}\|_{L^2(\Omega;\Gamma)} .
	\]
	In addition, since
	\[
	\|\zeta\|_{H^1(\Omega_R)}
	\le
	\|\zeta+\chi_h^e\|_{H^1(\Omega_R)}
	+
	\|\chi_h^e\|_{H^1(\Omega_R)}
	\lesssim
	\|\boldsymbol{E}\|_{\mathcal{H}^1(\Omega;\Gamma)}
	+
	\|u^i-Q_hu^i\|_{H^{1/2}(\Gamma)},
	\]
	we obtain by Lemma \ref{errJandJN} that
	{\footnotesize
		\begin{align*}
			\|\boldsymbol{\Psi}\|_{L^2(\Omega;\Gamma)}^2
			\lesssim&
			\left[
			\left(
			\sum_{T\in M_{h,i}}\eta_{T,i}^2
			+
			\sum_{T\in M_{h,e}}\eta_{T,e}^2
			+
			\sum_{S\in \mathcal{S}_h}\eta_S^2
			\right)^{1/2}
			+
			q^N
			\left( \left\|\frac{\partial u^i}{\partial \bm{\nu}} \right\|_{L^{2}(\Gamma)}+\left\| u^i \right\|_{H^{1/2}(\Gamma)}\right)
			+
			\|u^i-Q_hu^i\|_{H^{1/2}(\Gamma)}
			\right]
			\|\boldsymbol{\Psi}\|_{L^2(\Omega;\Gamma)}
			\\
			&+
			N^{-2}\|\zeta\|_{H^1\left(\Omega_R\right)}^2,
	\end{align*}}
	which further follows from 
	the Young's inequality that
	{\footnotesize
		\begin{align}
			\|\boldsymbol{\Psi}\|_{L^2(\Omega;\Gamma)}^2
			\lesssim&
			\left[
			\left(
			\sum_{T\in M_{h,i}}\eta_{T,i}^2
			+
			\sum_{T\in M_{h,e}}\eta_{T,e}^2
			+
			\sum_{S\in \mathcal{S}_h}\eta_S^2
			\right)^{1/2}
			+
			q^N
			\left( \left\|\frac{\partial u^i}{\partial \bm{\nu}} \right\|_{L^{2}(\Gamma)}+\left\| u^i \right\|_{H^{1/2}(\Gamma)}\right)
			+
			\|u^i-Q_hu^i\|_{H^{1/2}(\Gamma)}
			\right]^2
			\nonumber
			\\
			&+
			N^{-2}\|\boldsymbol{E}\|_{\mathcal{H}^1(\Omega;\Gamma)}^2 .
			\label{l2err}
	\end{align}}
	
	Combining (\ref{h1err}) and (\ref{l2err}), we get
	{\footnotesize
		\begin{align*}
			\|\boldsymbol{E}\|_{\mathcal{H}^1(\Omega;\Gamma)}^2
			\lesssim&
			\left[
			\left(
			\sum_{T\in M_{h,i}}\eta_{T,i}^2
			+
			\sum_{T\in M_{h,e}}\eta_{T,e}^2
			+
			\sum_{S\in \mathcal{S}_h}\eta_S^2
			\right)^{1/2}
			+
			q^N
			\left( \left\|\frac{\partial u^i}{\partial \bm{\nu}} \right\|_{L^{2}(\Gamma)}+\left\| u^i \right\|_{H^{1/2}(\Gamma)}\right)
			+
			\|u^i-Q_hu^i\|_{H^{1/2}(\Gamma)}
			\right]
			\|\boldsymbol{E}\|_{\mathcal{H}^1(\Omega;\Gamma)}
			\\
			&+
			\left[
			\left(
			\sum_{T\in M_{h,i}}\eta_{T,i}^2
			+
			\sum_{T\in M_{h,e}}\eta_{T,e}^2
			+
			\sum_{S\in \mathcal{S}_h}\eta_S^2
			\right)^{1/2}
			+
			q^N
			\left( \left\|\frac{\partial u^i}{\partial \bm{\nu}} \right\|_{L^{2}(\Gamma)}+\left\| u^i \right\|_{H^{1/2}(\Gamma)}\right)
			+
			\|u^i-Q_hu^i\|_{H^{1/2}(\Gamma)}
			\right]^2
			\\
			&+
			N^{-2}\|\boldsymbol{E}\|_{\mathcal{H}^1(\Omega;\Gamma)}^2 .
	\end{align*}}
	Choosing $N_0$ sufficiently large such that for all $N>N_0$, we obtain by Young's inequality that
	{\small
		\begin{align*}
			\|\boldsymbol{E}\|_{\mathcal{H}^1(\Omega;\Gamma)}
			\lesssim&
			\left(
			\sum_{T\in M_{h,i}}\eta_{T,i}^2
			+
			\sum_{T\in M_{h,e}}\eta_{T,e}^2
			+
			\sum_{S\in \mathcal{S}_h}\eta_S^2
			\right)^{1/2}
			+
			q^N
			\left( \left\|\frac{\partial u^i}{\partial \bm{\nu}} \right\|_{L^{2}(\Gamma)}+\left\| u^i \right\|_{H^{1/2}(\Gamma)}\right)
			+
			\|u^i-Q_hu^i\|_{H^{1/2}(\Gamma)} .
	\end{align*}}
	
	Finally, since
	\[
	\boldsymbol{\Psi}
	=
	(\xi,\zeta)
	=
	(\xi,\zeta+\chi_h^e)-(0,\chi_h^e)
	=
	\boldsymbol{E}-(0,\chi_h^e),
	\]
	we have
	\[
	\|\boldsymbol{\Psi}\|_{\mathcal{H}^1(\Omega;\Gamma)}
	\le
	\|\boldsymbol{E}\|_{\mathcal{H}^1(\Omega;\Gamma)}
	+
	\|\chi_h^e\|_{H^1(\Omega_R)}.
	\]
	Using again the lifting estimate (\ref{lifting}) for $\chi_h^e$, we arrive at
	{\small
		\begin{align*}
			\|\boldsymbol{U}-\boldsymbol{U}_h^N\|_{\mathcal{H}^1(\Omega;\Gamma)}
			\lesssim&
			\left(
			\sum_{T\in M_{h,i}}\eta_{T,i}^2
			+
			\sum_{T\in M_{h,e}}\eta_{T,e}^2
			+
			\sum_{S\in \mathcal{S}_h}\eta_S^2
			\right)^{1/2}
			+
			q^N
			\left( \left\|\frac{\partial u^i}{\partial \bm{\nu}} \right\|_{L^{2}(\Gamma)}+\left\| u^i \right\|_{H^{1/2}(\Gamma)}\right)
			+
			\|u^i-Q_hu^i\|_{H^{1/2}(\Gamma)} .
	\end{align*}}
	This completes the proof.
\end{proof}

\section{Numerical Examples}\label{numerical}
In this section several numerical examples are presented to demonstrate the effectiveness of
the proposed adaptive DtN-FEM.
Based on the a posteriori error estimate in Theorem \ref{posterior estimate}, we use the PDE toolbox of MATLAB to
implement the adaptive algorithm of the linear finite element method. 
It is shown in Theorem \ref{posterior estimate} that the a posteriori error estimator consists of the finite
element discretization error $\epsilon_h$, the DtN truncation error $\epsilon_N$, and the
projection error $\epsilon_Q$ caused by the approximation of the nonhomogeneous
transmission condition, where
\begin{align*}
	\epsilon_h &=
	\left(
	\sum_{T\in M_{h,i}}\eta_{T,i}^2
	+
	\sum_{T\in M_{h,e}}\eta_{T,e}^2
	+
	\sum_{S\in \mathcal{S}_h}\eta_S^2
	\right)^{1/2},\\
	\epsilon_N &=
	q^N
	\left( \left\|\frac{\partial u^i}{\partial \bm{\nu}} \right\|_{L^{2}(\Gamma)}+\left\| u^i \right\|_{H^{1/2}(\Gamma)}\right),\\
	\epsilon_Q &=
	\|u^i-Q_hu^i\|_{H^{1/2}(\Gamma)}.
\end{align*}

In the implementation, we choose proper $\tilde{R}$, $R$ and $N$ to ensure that the
finite element discretization error is not polluted by the DtN truncation error, or more specifically, $\epsilon_N$
is required to be enough smaller than $\epsilon_h$. For example, one can take $\epsilon_N \leq 10^{-8}$. For simplicity,
in the following numerical experiments, $\tilde{R}$ is chosen such that the obstacle is exactly
contained in the circle $B_{\tilde{R}}$, and $N$ is taken to be the smallest positive integer such that $\epsilon_N \leq 10^{-8}$
. The algorithm of the adaptive finite element DtN method used to solve the scattering problem in this paper follows the approach outlined in \cite[Algorithm 1]{JLLZ17}.
\newline

\begin{figure}
	\centering 
	\subfigure[]{\includegraphics[width=0.495\textwidth]{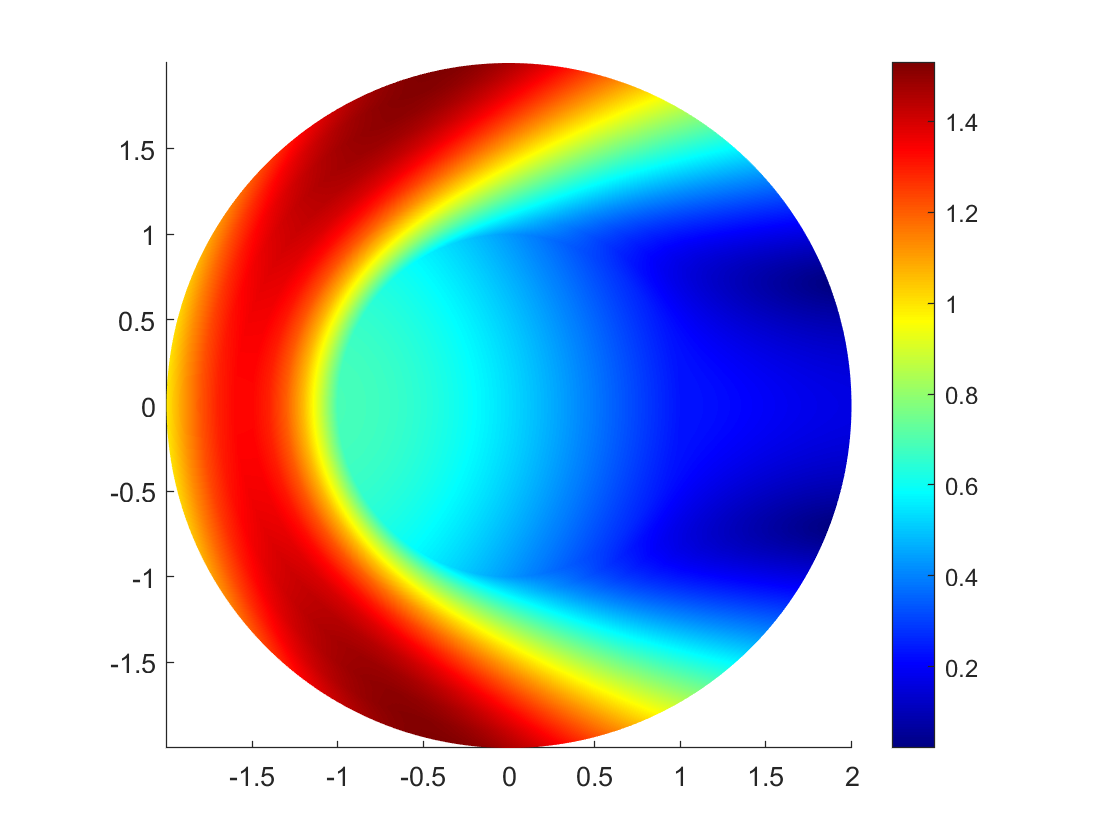}} 
	\subfigure[]{\includegraphics[width=0.495\textwidth]{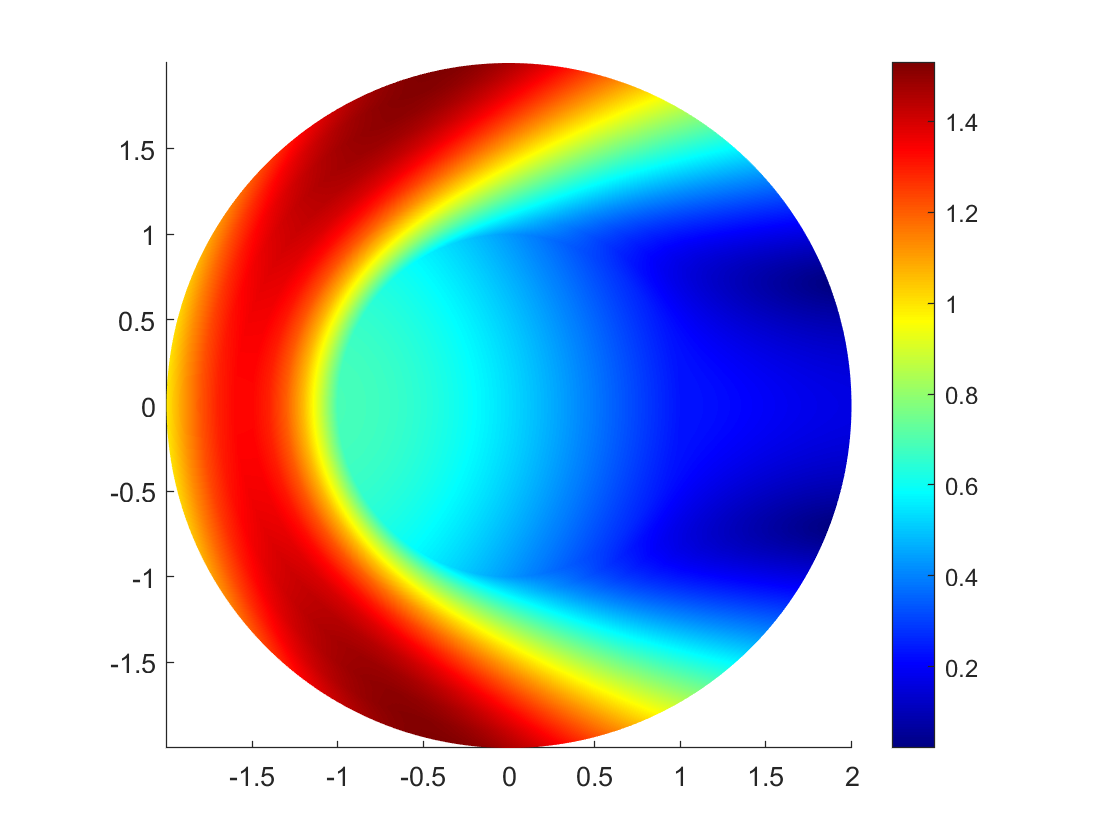}}
	\caption{Magnitudes of exact (a) and numerical total field (b) in Example 1}
	\label{ex1 sol}
\end{figure}

\begin{figure}
	\centering 
	\subfigure[]{\includegraphics[width=0.495\textwidth]{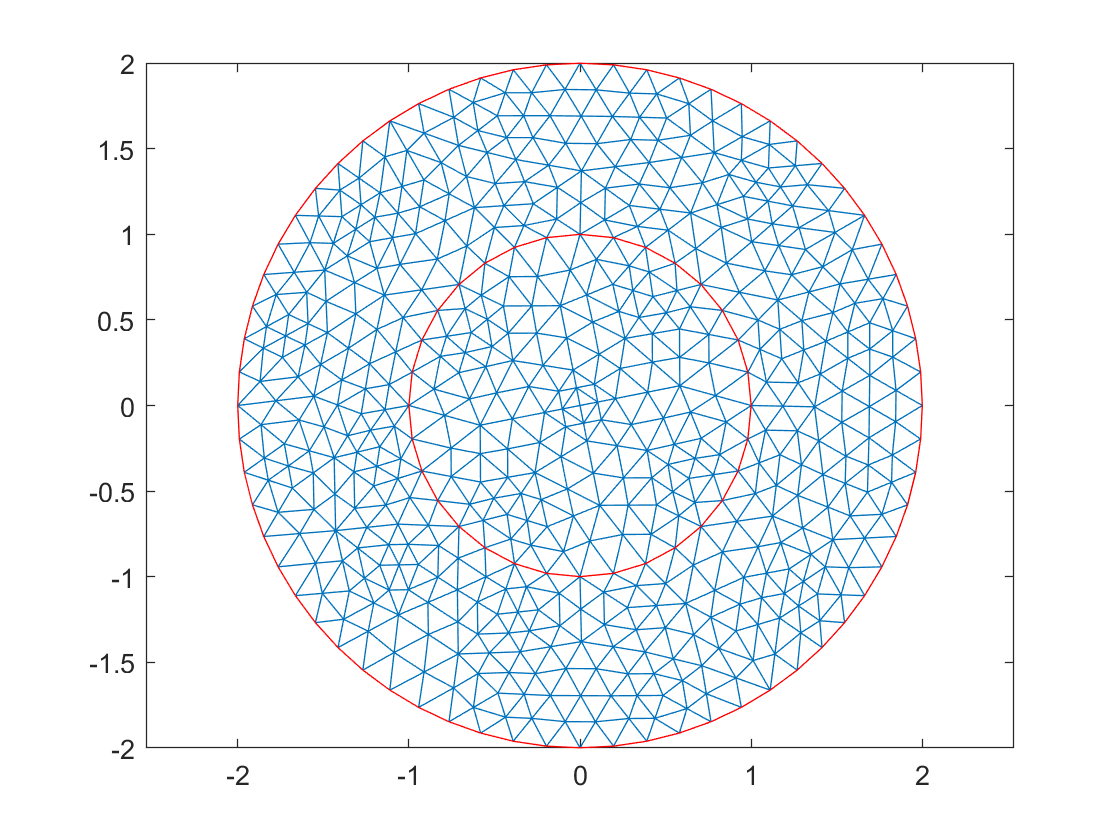}} 
	\subfigure[]{\includegraphics[width=0.495\textwidth]{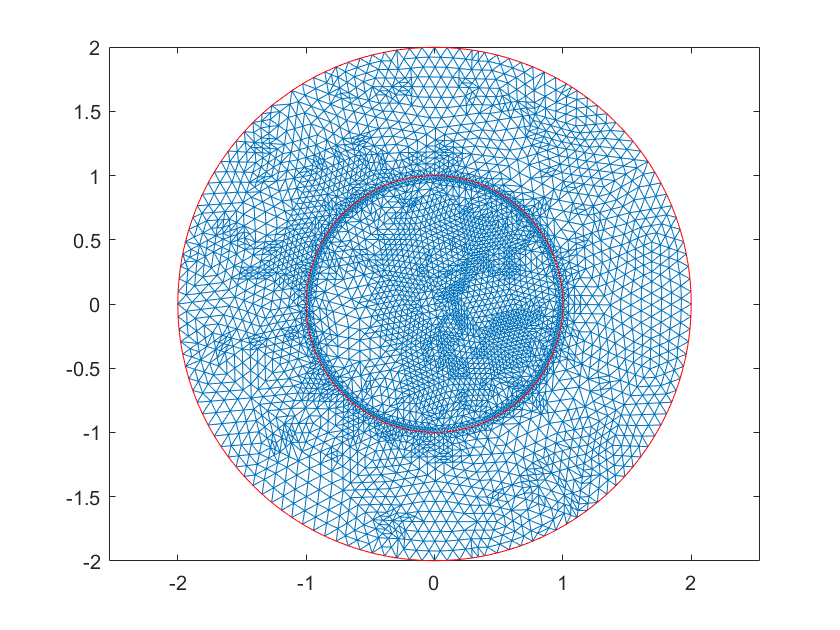}}
	\caption{Initial mesh (a) and adaptive mesh (b) in Example 1}
	\label{ex1 mesh}
\end{figure}

\begin{figure}
	\centering 
	\subfigure[]{\includegraphics[width=0.495\textwidth]{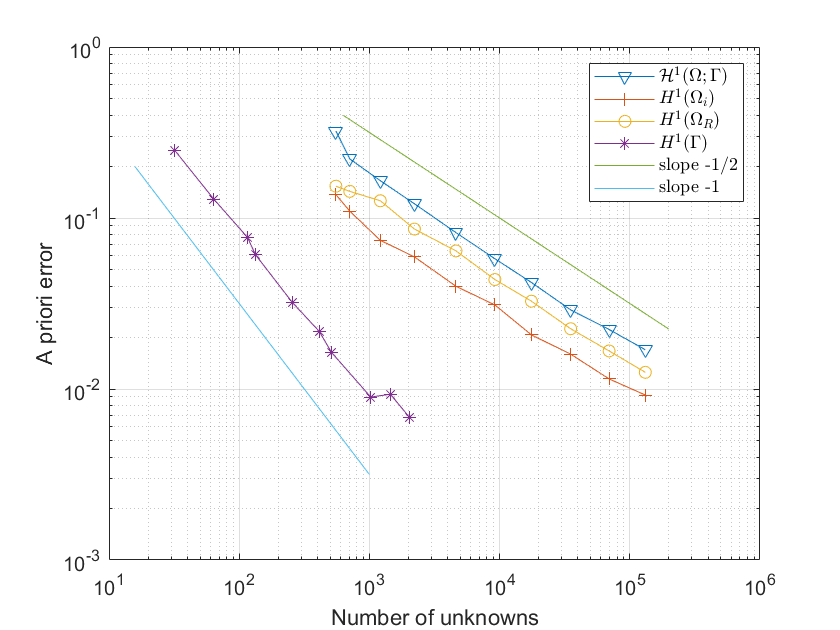}}
	\subfigure[]{\includegraphics[width=0.495\textwidth]{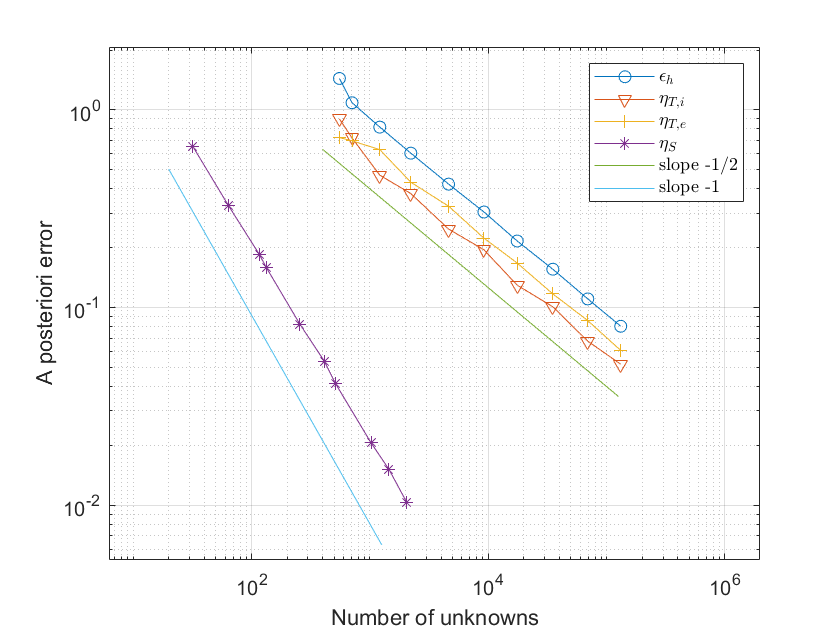}}
	\caption{Convergence rates of a priori (a)  and a posteriori (b) errors  of the adaptive refinement   in Example 1}
	\label{ex1 err}
\end{figure}

\textbf{Example~1} 
In this example,
we introduce a model problem for which analytical solutions are available by using separation of variables in polar coordinates. To this end, the parameters $n$, $\mu$ and $\gamma$ are assumed to be
constant.
Consider the scattering of a plane incident wave
$u^i=e^{\mathrm{i} \kappa \bm{x} \cdot \bm{d}}$ with the propagation direction $\bm{d}=(1,0)^{\top}$ by a disc-shaped obstacle  of radius $\hat{R}=1$. Set the parameters  $ R=2$ and $\tilde{R}=1$. The exact solutions $u$ and $u^s$ of (\ref{unbound}) can be written as

\begin{align*}
	& u(r, \theta)=\sum_{n \in \mathbb{Z}} a_n J_n\left(\kappa \sqrt{n_{r}} r\right) e^{\mathrm{i} n \theta}, \quad \forall r \leq \hat{R}, \\
	& u^s(r, \theta)=\sum_{n \in \mathbb{Z}} b_n H_n^{(1)}\left(\kappa r\right) e^{\mathrm{i} n \theta}, \quad \forall r \geq \hat{R},
\end{align*}

where $J_n(\cdot)$ is the Bessel function of the first kind with order $n$, and the Fourier coefficients $a_n$ and $b_n$ can be determined by the transmission conditions as
\begin{align*}
	&a_n  =\frac{\mathrm{i}^n \kappa\left(J_n^{\prime}\left(\kappa \hat{R}\right) H_n^{(1)}\left(\kappa \hat{R}\right)-J_n\left(\kappa \hat{R}\right) H_n^{(1)^{\prime}}\left(\kappa \hat{R}\right)\right)}{\left(\kappa \sqrt{n_{r}} J_n^{\prime}\left(\kappa \sqrt{n_{r}} \hat{R}\right)+\mu n^2 \hat{R}^{-2}J_n\left(\kappa \sqrt{n_{r}} \hat{R}\right)+\gamma J_n\left(\kappa \sqrt{n_{r}} \hat{R}\right)\right) H_n^{(1)}\left(\kappa \hat{R}\right)-\kappa J_n\left(\kappa \sqrt{n_{r}} \hat{R}\right) H_n^{(1)^{\prime}}\left(\kappa \hat{R}\right)}, \\
	&b_n=  \frac{\mathrm{i}^n\left(\kappa J_n^{\prime}\left(\kappa \hat{R}\right) J_n\left(\kappa \sqrt{n_{r}} \hat{R}\right)-\left(\kappa\sqrt{n_{r}} J_n^{\prime}\left(\kappa \sqrt{n_{r}} \hat{R}\right)+\mu n^2 \hat{R}^{-2}J_n\left(\kappa \sqrt{n_{r}} \hat{R}\right)+\gamma J_n\left(\kappa \sqrt{n_{r}} \hat{R}\right)\right) J_n\left(\kappa \hat{R}\right)\right)}{\left(\kappa \sqrt{n_{r}} J_n^{\prime}\left(\kappa \sqrt{n_{r}} \hat{R}\right)+\mu n^2 \hat{R}^{-2}J_n\left(\kappa \sqrt{n_{r}} \hat{R}\right)+\gamma J_n\left(\kappa \sqrt{n_{r}} \hat{R}\right)\right) H_n^{(1)}\left(\kappa \hat{R}\right)-\kappa J_n\left(\kappa \sqrt{n_{r}} \hat{R}\right) H_n^{(1)^{\prime}}\left(\kappa \hat{R}\right)},
\end{align*}
where the prime behind Bessel and Hankel functions denotes the first order derivative. 
To ensure the accuracy of the analytic solution, the infinite series of the exact solution are truncated using 21 terms for practical computation. The parameters are set as $\kappa = 1,n_{r} =4, ~ \mu =3$ and $\gamma = 0.5$.
We firstly check the accuracy of the our adaptive algorithm.
Fig. \ref{ex1 sol} shows the magnitudes of the exact and numerical total field. It can be clearly observed 
that the numerical solutions are in a perfect agreement with the exact series solutions. Fig. \ref{ex1 mesh} shows the initial mesh and the adaptive mesh, where the latter is obtained by 4 refinement iterations with 9,116 elements. It can be observed from Fig. \ref{ex1 mesh} (b) that the adaptive refinement is concentrated around the GIBC boundary. The reason for such a phenomenon lies in the fact that GIBC involves the high-order differential operator. 
Fig. \ref{ex1 err} presents the convergence rates of a priori and a posteriori error under adaptive mesh refinement. 
It can be observed that both a priori and a posteriori errors decays at the rate $\mathcal{O}\left(\mathrm{DoF}_h^{-1 / 2}\right)$, where $\text{DoF}_h$
denotes the number of nodal points of the mesh $\mathcal{M}_h$.
\newline

\begin{figure}
	\centering 
	\subfigure[]{\includegraphics[width=0.495\textwidth]{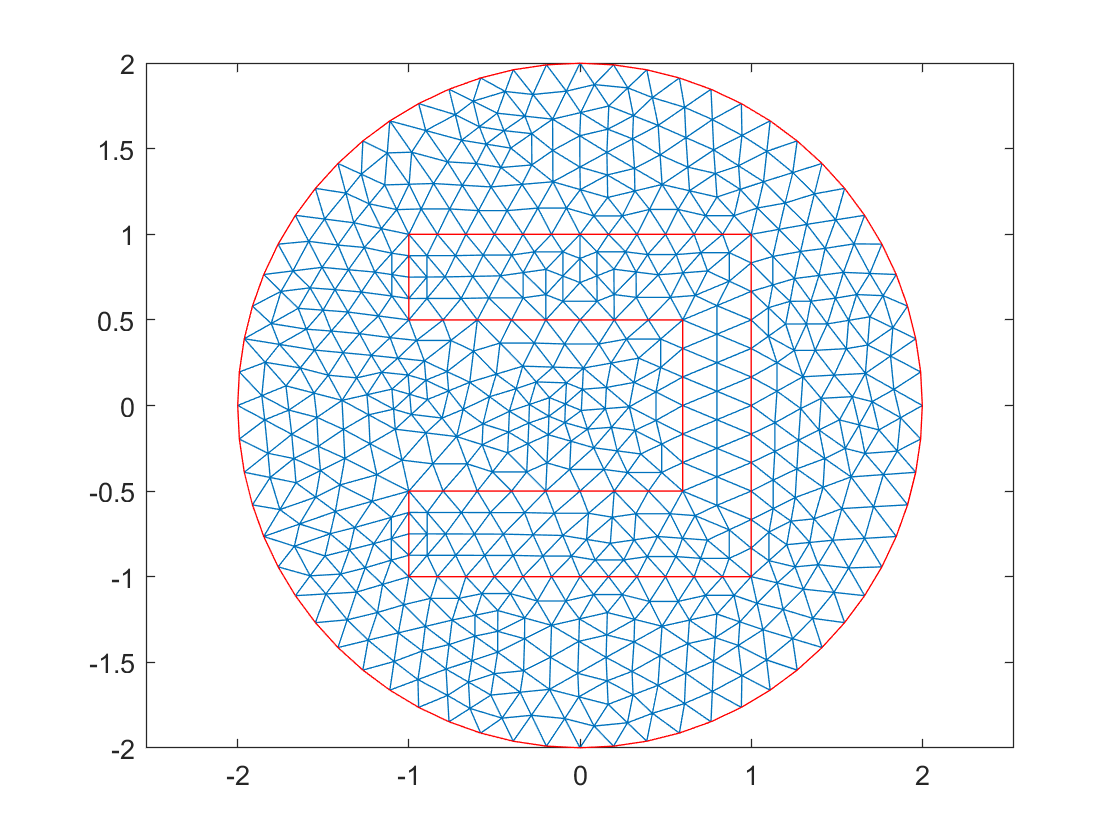}} 
	\subfigure[]{\includegraphics[width=0.495\textwidth]{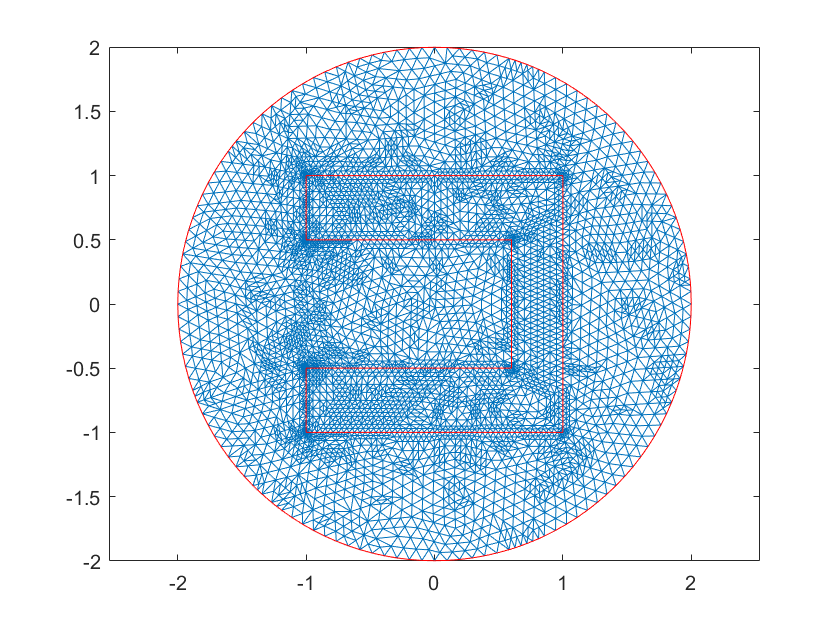}}
	\caption{Initial mesh (a) and adaptive mesh (b) with $\kappa = 2$ in Example 2}
	\label{ex2 mesh}
\end{figure}

\begin{figure}
	\centering 
	\subfigure[]{\includegraphics[width=0.495\textwidth]{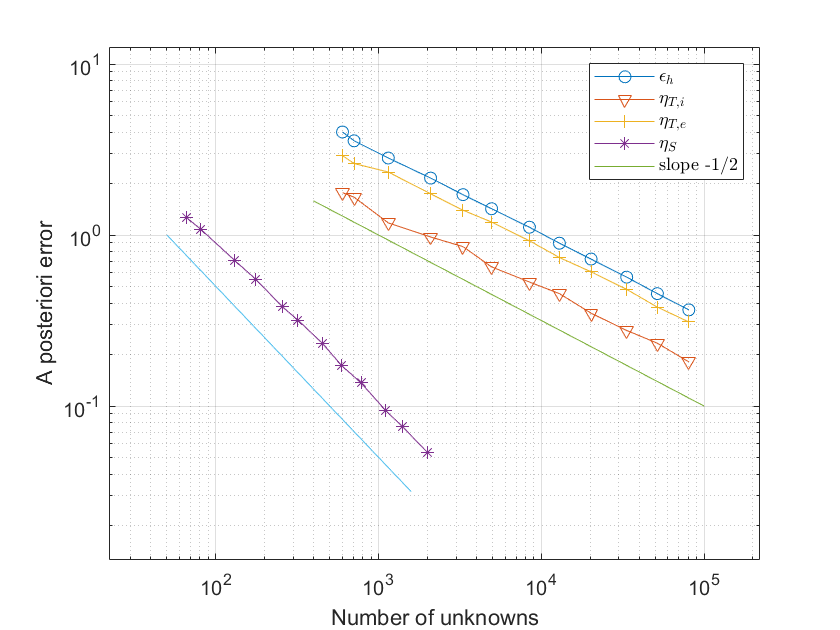}} 
	\subfigure[]{\includegraphics[width=0.495\textwidth]{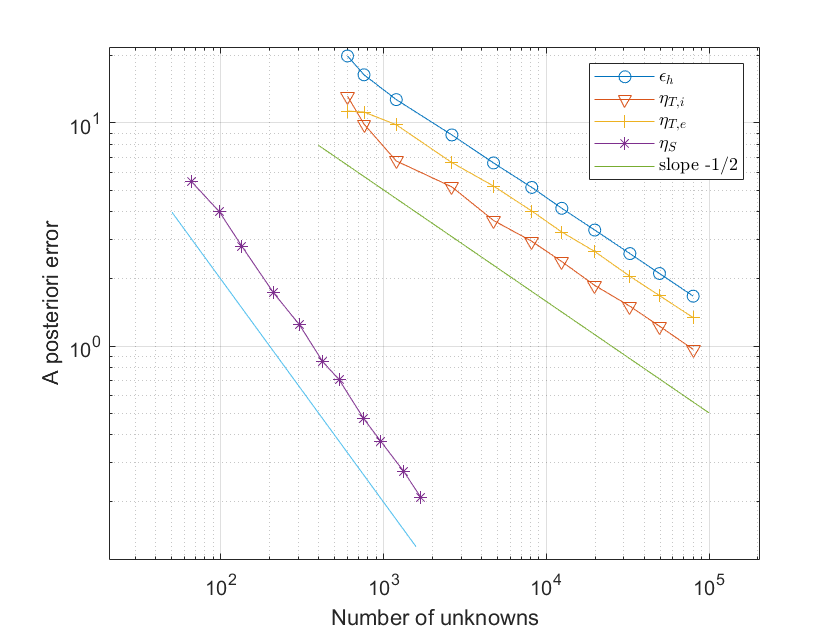}}
	\caption{Convergence rates of the a posteriori errors of the adaptive refinement with $\kappa = 2$ (a) and $\kappa = 4$ (b) in Example 2}
	\label{ex2 err}
\end{figure}

\textbf{Example~2}
This example concerns the scattering of the plane wave
$p^i=e^{\mathrm{i}\kappa\bm{x}\cdot \bm{d}}$ with the
propagation direction $\bm{d} = (1,0)^{\top}$ by a U-shaped obstacle, which is located in  $\{\boldsymbol{x}=\left(x_1, x_2\right)^{\top} \in \mathbb{R}^2:-1 \leq x_1 \leq 1, -1 \leq x_2 \leq 1\}$. This example does not have an analytical solution and the
solution contains singularity around the corners of the U-shaped obstacle. Set the parameters $n_{r} =4, ~ \mu =2.5-1.5\textup{i}$, $\gamma = 1.5-2\textup{i}$, $R = 2$ and $\tilde{R} = 1.42$.
Fig. \ref{ex2 mesh} presents the initial mesh and the related adaptive mesh with $\kappa = 2$, where the latter is obtained by 5 refinement iterations with 9,761 elements. It can be clearly observed that the adaptive refinement procedure automatically captures the geometric features of the obstacle and effectively concentrates mesh elements in the regions where the numerical solution exhibits singularity. In addition, Fig. \ref{ex2 err} demonstrates that the a posteriori error estimator can achieve quasi-optimal convergence rates under the adaptive refinements with $\kappa = 2$ and $4$.

\section{Conclusion}\label{conclusion}
In this paper, we study the Helmholtz transmission problem with the generalized impedance boundary conditions.
The  well-posedness of both the variational problem and its truncated formulation are established within a nonstandard Sobolev space framework. In addition, both the a priori and posteriori error estimates of the discrete problem are derived. Based on the a posteriori error estimated, an adaptive
finite element DtN method is also developed. Numerical results demonstrate the efficiency of the proposed method in solving the Helmholtz transmission problem with the generalized impedance boundary condition.
Future work will focus on extending the approach to the elastic and electromagnetic wave transmission problems with the generalized impedance boundary condition, where more complicated surface differential operators need to be considered.

\backmatter

\bmhead{Funding}
 This work of Z.Z. was partially supported by the Postgraduate Scientific Research Innovation Project of Xiangtan University N0.XDCX2026Y272.
    This work of L.L. was partially supported by the National Natural Science Foundation of China grant N0.12601798, the Beijing Natural Science Foundation No. JR26005 and the National Key R\&D Program of China No. 2024YFA1016000.
    This work of W.Y. was partially supported by the National Natural Science Foundation of China grant N0.12571441.
    This work of H.Y. was partially supported by the National Natural Science Foundation of China grant  N0.12301506.

\bmhead{Author Contribution}
    Zhe Zhu: conceptualization, methodology, software, formal analysis and investigation, writing-original draft preparation.
    Lei Lin: conceptualization, methodology, software, formal analysis and investigation, writing-original draft preparation.
    Wei Yang: conceptualization, methodology, formal analysis and investigation, supervision.
    Hongtao Yang: methodology, formal analysis and investigation.

\bmhead{Achowledgement}
The authors thank Prof. Tao Yin for valuable discussions.

\bmhead{Data availability}
The data that support the findings of this study are available from the corresponding author upon reasonable request.

\section*{Declarations}
\bmhead{Conflict of interest} 
The authors declare no competing interests.


\begin{thebibliography}{}
\bibitem{AFKPP13} Aurada, M.,  Feischl, M., Kemetm\"{u}ller, J., Page, M. and Praetorius, D.: Each $H^{1/2}$-stable projection yields convergence and quasi-optimality of adaptive FEM with inhomogeneous Dirichlet data in $R^d$. ESAIM Math. Model. Numer. Anal., 47(4), 1207--1235 (2013)

\bibitem{AFFKP15} Aurada, M., Feischl, M., F\"{u}hrer, T., Karkulik, M. and Praetorius, D.: Energy norm based error estimators
for adaptive BEM for hypersingular integral equations. Appl. Numer. Math., 95, 15--35 (2015)	

\bibitem{BW78} Babu\v{s}ka, I. and Werner, C.: Error estimates for adaptive finite element computations. SIAM J. Numer.
Anal., 15, 736--754 (1978)


\bibitem{BL96} Bendali, A. and Lemrabet, K.:
The effect of a thin coating on the scattering of a time-harmonic wave for the Helmholtz equation.
SIAM J. Appl. Math., 56(6), 1664--1693 (1996)


\bibitem{B94} Berenger, J.P.: A perfectly matched layer for the absorption of electromagnetic waves. J. Comput.
Phys., 114, 185--200 (1994)



\bibitem{BH10} Bourgeois, L. and Haddar, H.: Identification of generalized impedance boundary conditions in inverse scattering problems. Inverse Probl. Imaging, 4, 19-38 (2010)	

\bibitem{BCH10} Bourgeois, L., Chaulet, N. and Haddar, H.: Identification of Generalized Impedance Boundary Conditions: Some Numerical Issues, Tech. report RR-7449, INRIA, Paris, 2010.	

\bibitem{BC24} Bourgeois, L. and Chesnel, L.:
Generalized impedance boundary conditions with vanishing or sign-changing impedance.
SIAM J. Math. Anal., 56(3), 4223--4251 (2024)

\bibitem{CC06} Cakoni, F., and Colton, D.: Qualitative methods in inverse scattering theory: An introduction. Springer, (2006)

\bibitem{CHTP16} Cakoni, F., Haddar, H., de Teresa, I. and Monk, P.: Nondestructive testing of delaminated interface between two materials. SIAM J. Appl. Math., 76(6), 2306-2332 (2016)

\bibitem{CGP24} Caubet, F., Ghantous, J. and Pierre, C.: A priori error estimates of a Poisson equation with Ventcel boundary conditions on curved meshes. SiAM J. Numer. Anal.,  62(4), 1929-1955 (2024)

\bibitem{CW03} Chen, Z. and Wu, H.: An adaptive finite element method with perfectly matched absorbing layers for the
wave scattering by periodic structures. SIAM J. Numer. Anal., 41, 799--826 (2003)

\bibitem{EM77} Engquist, B. and Majda, A.: Absorbing boundary conditions for the numerical simulation of waves. Math.
Comp., 31, 629--651 (1977)

\bibitem{EM18} Eigel, M. and M\"{u}ller, R.: A posteriori error control for stationary coupled bulk-surface equations.
IMA J. Numer. Anal. 38(1), 271-298  (2018)

\bibitem{GYX17} Geng, H., Yin, T. and Xu, L.: A priori error estimates of the DtN-FEM for the transmission problem in acoustics. J. Comput. Appl. Math. 313, 1-17 (2017)	

\bibitem{GHL23} Granados, G., Harris, I. and Lee, H.: Reconstruction of extended regions in EIT with a generalized Robin transmission condition. Comms. on Analysis and Comp., 1(4), 347-368 (2023)	

\bibitem{GHK25} Granados, G., Harris, I. and Kleefeld, A.:  Direct and inverse scattering for an isotropic medium with a second-order boundary condition. Inverse Probl. Imaging,(2026) DOI: 10.3934/ipi.2026066

\bibitem{HJN05} Haddar, H., Joly, P. and Nguyen, H.:
Generalized impedance boundary conditions for scattering by strongly absorbing obstacles: the scalar case.
Math. Models Methods Appl. Sci., 15 (8), 273--1300 (2005)

\bibitem{H15}Hedenmalm H.:On the uniqueness theorem of Holmgren. Math. Z., 281(1): 357-378(2015) 

\bibitem{HNPX11} Hsiao,  G.C., Nigam, N., Pasciak, J.E. and  Xu, L.: Error analysis of the DtN-FEM for the scattering problem in acoustics via Fourier analysis. J. Comput. Appl. Math., 235(17), 4949-4965 (2011)	 

\bibitem{KCDQ15} Kashiwabara, T., Colciago, C., Ded\`{e}, L. and Quarteroni, A.: Well-posedness, regularity, and convergence analysis of the finite element approximation of a generalized Robin boundary value problem. SIAM J. Numer. Anal., 53, 105-126 (2015)

\bibitem{K18} Kress, R.: Integral equation methods in inverse obstacle scattering with a generalized impedance boundary condition, in: Contemporary Computational Mathematics-A Celebration of the 80th Birthday of Ian Sloan, Springer,  721-740 (2018).	

\bibitem{JLLZ17} Jiang, X., Li, P., Lv J. and Zheng, W.: An adaptive finite element method for the wave scattering with transparent boundary condition. J. Sci. Comput., 72, 936-956 (2017)

\bibitem{JLLWWZ22} Jiang, X., Li, P., Lv J., Wang, Z., Wu, H. and Zheng, W.:  An adaptive edge finite element DtN method for Maxwell?s
equations in biperiodic structures. IMA J. Numer. Anal., 42(3), 2794--2828 (2022)

\bibitem{LLL25} Li, S., Lin, L. and Lv. J.: A posteriori error estimate and adaptive algorithm of the finite element method for elastic
scattering from anisotropic media with transparent boundary condition. Internat. J. Numer. Methods Engrg., 126
(22), e70177 (2025)

\bibitem{LY20} Li, P. and Yuan, X.: Convergence of an adaptive finite element DtN method for the elastic wave scattering
by periodic structures. Comput. Methods Appl. Mech. Engrg., 360, 112722 (2020)

\bibitem{LY22} Li, P. and Yuan, X.: An adaptive finite element DtN method for the elastic wave scattering problem. Numer.
Math., 150(4), 993--1033 (2022)

\bibitem{LLL24} Lin, L., Lv, J. and Li, S.: An adaptive finite element DtN method for the acoustic-elastic interaction
problem. Adv. Comput. Math., 50(4), 67 (2024)

\bibitem{LL25} Lin, L. and Lv, J.: An adaptive finite element DtN method for the acoustic-elastic interaction
problem in periodic structures. Adv. Comput. Math., 51(4), 41 (2025)


\bibitem{SZ90} Scott, L.R. and Zhang, S.: Finite element interpolation of nonsmooth functions satisfying
boundary conditions. Math. Comp., 54, 483-493 (1990)

\bibitem{WLXY25} Wang, Y., Li, Li., Xu, L. and Yin, T.: An adaptive Dirichlet-to-Neumann finite element method for the 
thermoelastic scattering problem. J. Comput. Phys., 534, 114016 (2025) 

\bibitem{WBLLW15} Wang, Z., Bao, G., Li, J., Li, P. and Wu, H.: An adaptive finite element method for the diffraction grating
problem with transparent boundary condition. SIAM J. Numer. Anal., 53, 1585--1607 (2015)

\bibitem{XY21} Xu, L. and Yin, T.: Analysis of the Fourier series Dirichlet-to-Neumann boundary condition of the Helmholtz equation and its application to finite element methods. Numer. Math., 147(4), 967--996 (2021) 

\bibitem{Y19} Yaman, O.I.: Reconstruction of generalized impedance functions for 3D acoustic scattering. J. Comput. Phys., 392, 444--455 (2019)	
	
\end{thebibliography}
\end{document}